\documentclass[a4paper,12pt]{amsart}
\usepackage{amsmath,amssymb,colordvi}
\usepackage{multirow}
\usepackage{xcolor}
\usepackage{verbatim}
\newtheorem{theorem}{Theorem}

\newtheorem{lemma}[theorem]{Lemma}

\newtheorem{proposition}[theorem]{Proposition}
\newtheorem{definition}[theorem]{Definition}

\newtheorem{remark}[theorem]{\it Remark}

\def\N{\mathbb N}
\def\TT{\mathbb T}

\def\NN{\mathbb N}
\def\CC{\mathbb C}
\def\CC{\mathbb C}
\def\C{\mathbb C}
\def\DD{\mathbb D}
\def\R{\mathbb R}
\def\RR{\mathbb R}

\begin{document}

\title[The Discrete Laguerre Operator on \(\ell^p\)]
{The Discrete Laguerre Operator on \(\ell^p\): Spectra, Heat Semigroups and Factorizations}

\author{Rodrigo Barber\'an and Pedro J. Miana}
%    Address of record for the research reported here
\address{Departamento de
Matem\'aticas, Instituto Universitario de Matem\'aticas y Aplicaciones, Universidad de Zaragoza,  50009 Zaragoza, Spain.}
 \email{rbarberan@unizar.es, pjmiana@unizar.es}

\thanks{The first author has been supported by PTA2024-024763-I, of MICIU/AEI/10.13039/501100011033 and FSE+. The second author has been partially supported by PID2025-169474NB-C22, DGI-FEDER, of the MICIU and Project E48-26R, Gobierno de Arag\'on, Spain}

% General info

% dedicated to Klair Sauvignon


\begin{abstract} We study the discrete Laguerre operator and its associated heat
semigroup on the sequence spaces $\ell^p$, $1\leq p\leq\infty$,
as well as on $c_0$. We first solve explicitly the inhomogeneous
Laguerre equation and obtain a Green kernel representation for the
resolvent. This allows us to determine the spectrum and its point,
continuous, residual, and approximate point components. We then
study the discrete Laguerre heat semigroup, including its holomorphic
extension, norm estimates, and spectral decomposition. Finally, we
establish factorization formulas connecting the Laguerre heat
semigroup with two binomial semigroups arising in the theory of
generalized Ces\`aro operators. In particular, we obtain direct and
inverse factorizations between these semigroups, the latter based on
kernel estimates obtained by the saddle-point method.
\end{abstract}

\date{}

\maketitle

\section*{Introduction}

\setcounter{theorem}{0}
\setcounter{equation}{0}

Discrete Laguerre operators form a distinguished class of Jacobi
operators whose spectral theory is closely connected with Laguerre
and Jacobi polynomials. Besides their intrinsic interest as discrete
counterparts of classical differential operators, they arise naturally
in the study of noncommutative solitons, discrete Schrödinger equations,
orthogonal polynomials, and Markov semigroups. In recent years, several
aspects of these operators have been investigated, with particular
emphasis on their spectral representation, dispersive properties, and
heat kernels, see \cite{KKG,Kos1,Kos2} and references therein.

The discrete Laguerre operator considered in this paper is the
second-order difference expression
\[
 (Hb)(n)
 =
 -(n+1)b(n+1)+(2n+1)b(n)-nb(n-1),
 \qquad n\geq0,
\]
with the convention $b(-1)=0$. It is the Jacobi operator associated
with the classical Laguerre polynomials $(L_n)_{n\geq0}$. In the
Hilbert space $\ell^2$, its spectral representation is particularly
transparent: the Laguerre transform diagonalizes $H$ as the
multiplication operator by the independent variable on
$L^2(\mathbb R_+,e^{-x}\,dx)$.

The spectral and dynamical properties of discrete Laguerre operators
have received considerable attention. Kostenko and Teschl
\cite{Kos1} obtained an explicit representation of the
kernel of the unitary group generated by the discrete Laguerre
operator in terms of Jacobi polynomials and established sharp
$\ell^1$--$\ell^\infty$ dispersive estimates. This connection was
developed further by Koornwinder, Kostenko and Teschl
\cite{KKG}, who related dispersive estimates
for generalized discrete Laguerre operators to Bernstein-type
inequalities for Jacobi polynomials. More recently, Kostenko
\cite{Kos2} computed explicitly the corresponding heat
kernels, again in terms of Jacobi polynomials, and used these formulas
to study ultracontractivity, recurrence, stochastic completeness,
Hardy inequalities, and spectral estimates for perturbations.

For the general spectral theory of Jacobi operators, we refer to \cite{Teschl}, and for the broader framework of heat kernels and their spectral properties, to \cite{Davies}.

Most of these investigations are naturally formulated in the
Hilbert-space setting, where self-adjointness and the orthogonal
Laguerre transform provide powerful spectral tools. The purpose of
the present paper is different. We study the discrete Laguerre
difference expression and its heat semigroup directly on the whole
scale of sequence spaces $
             \ell^p$ for $1\leq p\leq\infty,$
as well as on $c_0$. Our approach is based on the explicit solution
of the associated inhomogeneous Laguerre equation, estimates for
Laguerre polynomials and functions of the second kind, generating
functions, and semigroup methods. In particular, it does not rely
exclusively on the Hilbert-space spectral representation and allows
us to exhibit phenomena which depend essentially on $p$.

Our starting point is the inhomogeneous discrete Laguerre equation
\[
                    (\lambda-H)b=a.
\]
Besides the classical solution $L_n(\lambda)$ of the homogeneous
equation, we introduce a second family $(Q_n(\lambda))_{n\geq0}$ and
derive a discrete variation-of-constants formula describing all
solutions of the inhomogeneous problem. The polynomials $Q_n$ admit an integral representation in terms of Laguerre polynomials. Later, for $\lambda\in\mathbb C\setminus[0,\infty)$, we introduce the associated functions of the second kind $\mathcal Q_n(\lambda)$, which can be represented by Tricomi's confluent hypergeometric function. Combining these formulas with the corresponding Wronskian identities, we obtain an explicit Green kernel for $\lambda-H$.

This Green kernel provides a direct approach to the resolvent problem
on $\ell^p$. We prove that, for
$\lambda\in\mathbb C\setminus[0,\infty)$, the equation
$
                    (\lambda-H_p)b=a
$
has a unique solution in $\ell^p$, for every $1\leq p\leq\infty$,
and that the corresponding Green operator is bounded simultaneously
on $\ell^1$ and $\ell^\infty$. Interpolation then gives boundedness
on every intermediate $\ell^p$ space. As a consequence, the spectrum
of the maximal Laguerre realization is
\[
                       \sigma(H_p)=[0,\infty),
                       \qquad 1\leq p\leq\infty.
\]
We go further and determine the point, continuous, residual, and
approximate point spectra. The resulting decomposition exhibits a
genuine dependence on $p$. In particular, the behavior changes at
$p=4$: positive-energy Laguerre solutions belong to $\ell^p$
precisely beyond the corresponding critical exponent (Theorem \ref{spectrum}). The endpoint
space $\ell^\infty$ requires separate attention, since the maximal
realization is not densely defined there. We therefore also study
the natural realization on $c_0$ and determine its spectral
decomposition.

The second part of the paper is devoted to the discrete Laguerre
heat semigroup. Starting from the explicit Laguerre kernel
$K_z(n,m)$, we establish its basic analytic, symmetry, generating
function, and semigroup properties. For positive time the kernel is
positive and doubly stochastic, and consequently determines a
symmetric contraction semigroup
$
                    W_p(t)=e^{-tH_p}
$
on every $\ell^p$, $1\leq p\leq\infty$. For $1\leq p<\infty$ this
is a $C_0$-semigroup with generator $-H_p$; on $\ell^\infty$ the
corresponding semigroup is naturally weak-$*$ continuous.

For $1<p<\infty$ we prove, by means of the general holomorphy theorem
for symmetric contraction semigroups, that $(W_p(t))_{t\geq0}$
extends to a bounded holomorphic semigroup on the sector
\[
 \Sigma_{\phi_p},
 \qquad
 \phi_p
 =
 \arccos\left|1-\frac{2}{p}\right|
 =
 \arcsin\frac{2\sqrt{p-1}}{p}.
\]
We also obtain an explicit estimate for the shifted complex-time
semigroup,
\[
 \|W_p(z+1)\|_{\mathcal B(\ell^p)}
 \leq
 \left(\frac{|z|}{\Re z}\right)^{2|1/p-1/2|},
 \qquad \Re z>0.
\]
The proof uses a Poisson-transform representation which connects the
discrete Laguerre semigroup with the radial heat semigroup on
$\mathbb R^2$ (\cite{AMM, Mi}). In the Hilbert-space case the Laguerre transform gives
the exact identity $
                    \|W_2(z)\|_{\mathcal B(\ell^2)}=1,$ for $\Re z\geq0.$

We subsequently determine the spectral decomposition of $W_p(t)$.
For every $t>0$ its spectrum is
\[
                         \sigma(W_p(t))=[0,1],
\]
and the point, continuous, residual, and approximate point spectra
are described explicitly for the full range
$1\leq p\leq\infty$ (Theorem \ref{thm:spectrum-Wp}) as well as for the realization on $c_0$.
Thus the spectral information for the difference operator $H_p$
is transferred to the heat semigroup, while the endpoint cases are
handled separately when the usual spectral mapping arguments require
additional care.

A further aim of the paper is to connect the discrete Laguerre heat
semigroup with two binomial semigroups previously appearing in the
study of generalized Cesàro operators and fractional finite
differences. Let $(T_p(t))_{t\geq0}$ and $(S_p(t))_{t\geq0}$ denote
these two positive contraction semigroups (strongly continuous for $1\le p<\infty$ and weak-$*$ continuous for $p=\infty$), defined by
\begin{eqnarray}\label{semis}
{T}_p(t)a(n)&:=&e^{-{\frac{t}{ p}}}\displaystyle\sum_{j=0}^n{n \choose j}e^{-tj}(1-e^{-t})^{n-j}a(j),\cr
{S}_p(t)a(n)&:=&e^{-t(1-{1\over p})}e^{-tn}\displaystyle\sum_{j=n}^{\infty}{j\choose n}(1-e^{-t})^{j-n}a(j),
\end{eqnarray}
for $n\in \N_0$ and $a\in \ell^p$ (\cite[Section 4]{AM2018}). Their generators,
$A_p$ and $B_p$, satisfy the remarkable algebraic identities on $c_{00}$
\[
                   A_p+B_p=-H,
                   \qquad
                   [A_p,B_p]=-H.
\]
Although $A_p$ and $B_p$ do not commute, we prove exact
factorization formulas relating their products to the Laguerre
semigroup. In particular,
\[
 T_p(t)S_p(t)=W_p(e^t-1),
 \qquad
 S_p(t)T_p(t)=W_p(1-e^{-t}),
\]
together with further mixed factorizations (Theorem \ref{thm:TS-Laguerre-factorization}). These identities provide
a direct bridge between binomial/Cesàro-type semigroups and the
discrete Laguerre heat flow.

We also establish factorizations in the converse direction. For
sufficiently small $\varepsilon>0$ there exist bounded operators
$R_{\varepsilon,p}$ and $Q_{\varepsilon,p}$ on $\ell^p$ such that
\[
             T_p(t)=R_{\varepsilon,p}W_p(\varepsilon),
             \qquad
             S_p(t)=Q_{\varepsilon,p}W_p(\varepsilon).
\]
More precisely, the first factorization holds whenever
$
              0<\varepsilon<\frac{1-e^{-t}}{2},
$
whereas the second one holds whenever
$
              0<\varepsilon<\frac{e^t-1}{2}.
$
The proof is based on generating functions and a saddle-point
analysis of the corresponding matrix coefficients. We obtain
Gaussian--exponential estimates concentrated respectively around
$n=e^tm$ and $n=e^{-t}m$. Uniform row and column estimates then yield
the boundedness of the factors by Schur's test. These inverse
factorizations complement the exact product identities above and
show that the Laguerre heat semigroup provides a common factor for
both binomial semigroups (Theorem \ref{factor}).

The paper is organized as follows. Section~1 develops the algebraic
theory of the inhomogeneous Laguerre equation and introduces the
second solution $Q_n$. Section~2 studies the maximal realizations
$H_p$ on $\ell^p$ and determines their resolvent and spectral
decomposition. Section~3 is devoted to the discrete Laguerre heat
semigroup, its holomorphic extension, norm estimates, and spectrum. Finally,
in Section~4 we establish the factorization formulas connecting
$W_p$, $T_p$, and $S_p$, including the bounded inverse
factorizations.

\medskip

\noindent{\bf Notation.} We write $\NN_0:=\N\cup\{0\},$ $\DD=\{z\in \CC\, :\, \vert z\vert<1\}$, $\TT=\{z\in \CC\, :\, \vert z\vert=1\}$ and set $\CC_{-}=\{z\in \CC\, :\, \Re z<0\}$ and $\CC_{+}=\{z\in \CC\, :\, \Re z>0\}$. For $1\le p\le \infty$, we consider the conjugate exponent $p'\in [1,\infty]$ such that
$$
{1\over p}+{1\over p'}=1,
$$
with  the usual convention $(1)'=\infty$. For $1\leq p<\infty$, let $\ell^p$ denote the space of complex sequences $a=(a(n))_{n\ge0}$ such that
$$
\Vert a \Vert_p:=\left(\sum_{n=0}^\infty \vert a(n)\vert^p\right)^{1\over p}<\infty,
$$
and $\Vert a\Vert_\infty:=\sup_n\vert a(n)\vert<\infty.$ 

Throughout the paper, $\lfloor x\rfloor$ denotes the integer part (or floor) of $x$, that is, \[ \lfloor x\rfloor := \max\{m\in\mathbb Z:m\leq x\}. \]
The notation
$
f_n\sim g_n,$ when $n\to\infty,
$
means that \(f_n/g_n\to1\). On the other hand, we write
$
f_n\asymp g_n
$
if there exist constants \(c,C>0\) such that \(c|g_n|\le |f_n|\le C|g_n|\) for all sufficiently large \(n\). Thus, \(\sim\) denotes asymptotic equivalence, whereas \(\asymp\) indicates comparability up to multiplicative constants.

For $n\in\N_0$, we denote by $e_n$ the canonical unit vector in the sequence spaces, that is, $e_n(m)=\delta_{n,m}$ for $m\in\N_0$. Given a set $I$, the characteristic function $\chi_I$ is defined by
$
\chi_I(u)=\begin{cases}  0, \quad & u\not \in I,\\1, & u \in I.\end{cases}
$

Lastly, we recall the spectral conventions used throughout the paper. The resolvent set of a closed operator $T$ is denoted by $\rho(T)$, and its spectrum by $\sigma(T)$. The dual operator is denoted by $T^*$.

We use the following disjoint decomposition of the spectrum. For a
closed operator \(T\), we write
\begin{eqnarray*}
    \sigma_{p}(T)
    &:=&
    \left\{
        \lambda\in\mathbb C:
        \lambda-T \text{ is not injective}
    \right\},\\
    \sigma_{c}(T)
    &:=&
    \left\{
        \lambda\in\mathbb C:
        \lambda-T \text{ is injective, }
        \overline{\operatorname{Ran}(\lambda-T)}=X,
        \operatorname{Ran}(\lambda-T)\neq X
    \right\},\\
    \sigma_{r}(T)
    &:=&
    \left\{
        \lambda\in\mathbb C:
        \lambda-T \text{ is injective and }
        \overline{\operatorname{Ran}(\lambda-T)}\neq X
    \right\}.
\end{eqnarray*}
Thus, $
    \sigma(T)
    =
    \sigma_{p}(T)
    \,\dot\cup\,
    \sigma_{c}(T)
    \,\dot\cup\,
    \sigma_{r}(T).
$ The approximate point spectrum is
\[
    \sigma_{\mathrm{ap}}(T)
    :=
    \left\{
        \lambda\in\mathbb C:
        \text{there exists }(u_k)\subset D(T)
        \text{ such that }
        \|u_k\|=1,\ 
        \|(\lambda-T)u_k\|\longrightarrow0
    \right\}.
\]

Finally, the essential spectrum is understood in the Fredholm sense:
\[
    \sigma_{\mathrm{ess}}(T)
    :=
    \left\{
        \lambda\in\mathbb C:
        \lambda-T \text{ is not Fredholm}
    \right\}.
\]

\section{Laguerre polynomials and the inhomogeneous Laguerre equation}
\label{sec:laguerre-equation}

\setcounter{theorem}{0}
\setcounter{equation}{0}

The Laguerre polynomials of order zero are defined by
$$
    L_n(z)
    :=
    \sum_{k=0}^{n}
    \binom{n}{k}\frac{(-z)^k}{k!},
    \qquad n\in\mathbb N_0,\quad z\in\mathbb C.
$$
The first polynomials are
\[
    L_0(z)=1,\qquad
    L_1(z)=1-z,\qquad
    L_2(z)=1-2z+\frac{z^2}{2}.
\]
They satisfy the three-term recurrence relation
\begin{equation}
    (n+1)L_{n+1}(z)
    +(z-2n-1)L_n(z)
    +nL_{n-1}(z)=0,
    \qquad n\geq0,
    \label{Laguerre-recurrence}
\end{equation}
where the last term is omitted when \(n=0\).

Their generating function is
\begin{equation}
    \sum_{n=0}^{\infty}L_n(z)w^n
    =
    \frac{1}{1-w}
    \exp\left(-\frac{zw}{1-w}\right),
    \qquad |w|<1.
    \label{eq:Laguerre-generating-function}
\end{equation}

The classical Perron asymptotic formula for Laguerre polynomials gives,
uniformly for $\lambda$ in compact subsets of
$\mathbb C\setminus[0,\infty)$,
\begin{equation}\label{planche}
    L_n(\lambda)
    =
    \frac{e^{\lambda/2}}
         {2\sqrt{\pi}}\,
    (-\lambda)^{-1/4}
    n^{-1/4}
    e^{\,2\sqrt{-\lambda n}}
    \big(1+O(n^{-1/2})\big),
\end{equation}
see \cite[Section 8.22]{Szego}. On the other hand, the Plancherel--Rotach asymptotic formula gives
\begin{equation}
    L_n(x)
    =
    \frac{e^{x/2}}{\sqrt{\pi}\,x^{1/4}}
    n^{-1/4}
    \left(
        \cos\left(2\sqrt{nx}-\frac{\pi}{4}\right)
        +O(n^{-1/2}) \right), \qquad x>0,
    \label{eq:Laguerre-asymptotic-positive}
\end{equation}
as \(n\to\infty\).

Now we consider the discrete Laguerre difference expression
\begin{equation}
    (Hb)(n)
    :=
    -(n+1)b(n+1)
    +(2n+1)b(n)
    -n b(n-1),
    \qquad n\geq0,
    \label{eq:discrete-Laguerre-operator}
\end{equation}
with the convention \(b(-1)=0\). Equivalently,
\begin{equation}
    (Hb)(n)
    =
    -(n+1)\Delta b(n)
    +n\Delta b(n-1),
    \label{eq:Laguerre-divergence-lp}
\end{equation}
where $
    \Delta b(n):=b(n+1)-b(n).$

The recurrence relation (\ref{Laguerre-recurrence}) immediately
implies that
$
    H\bigl(L_n(z)\bigr)_{n\geq0}
    =
    z\bigl(L_n(z)\bigr)_{n\geq0}.
$
Thus, for every \(z\in\mathbb C\), the sequence $
    \bigl(L_n(z)\bigr)_{n\geq0}
$
is a formal eigenvector of \(H\) associated with the spectral
parameter \(z\).

Let \(\lambda\in\mathbb C\). The homogeneous equation
\begin{equation}
    (\lambda-H)b=0
    \label{eq:homogeneous-equation}
\end{equation}
is equivalent to
\begin{equation}
    (n+1)b(n+1)
    +(\lambda-2n-1)b(n)
    +n b(n-1)=0, \quad n\geq0.
     \label{eq:homogeneous-recurrence}
     \end{equation}
For \(n=0\), one obtains
$
    b(1)=(1-\lambda)b(0).
$
Consequently, the boundary condition \(b(-1)=0\) reduces the space of
solutions of \eqref{eq:homogeneous-equation} to a one-dimensional space. In fact, 
every solution of \((\lambda-H)b=0\) is of the form
\begin{equation}
    b(n)=cL_n(\lambda),
    \qquad n\geq0,
    \label{eq:homogeneous-solution}
\end{equation}
for some \(c\in\mathbb C\). Indeed
if \(c=b(0)\), then the sequences \(b(n)\) and \(cL_n(\lambda)\)
have the same values at \(n=0\) and \(n=1\). Since both satisfy the
second-order recurrence (\ref{eq:homogeneous-recurrence}), they
coincide for every \(n\geq0\).

For the resolution of the inhomogeneous equation, it is useful to
introduce a second solution of the recurrence away from the left
endpoint, $b(-1)=0$. Following the general terminology for orthogonal polynomials (see, for
instance, \cite{Chihara}), we define the Laguerre polynomials
of the second kind, denoted by $(Q_n)_{n\geq0}$, as the solution of
\eqref{eq:homogeneous-recurrence} for $n\geq1$, determined by the initial conditions
\begin{equation}
    Q_0(\lambda)=0,
    \qquad
    Q_1(\lambda)=1.
    \label{eq:Q-initial}
\end{equation}
It follows immediately from the recurrence that $Q_n$ is a polynomial
of degree $n-1$ for every $n\geq1$. The first few polynomials are
\[
\begin{aligned}
    Q_0(\lambda)&=0,\qquad
    Q_1(\lambda)=1,\qquad
    Q_2(\lambda)=\frac{3-\lambda}{2},\\
    Q_3(\lambda)&=\frac{\lambda^2-8\lambda+11}{6},\qquad
    Q_4(\lambda)=
    \frac{-\lambda^3+15\lambda^2-58\lambda+50}{24}.
\end{aligned}
\]

The two solutions $(L_n(\lambda))_{n\geq0}$ and
$(Q_n(\lambda))_{n\geq0}$ are linearly independent. More precisely,
their discrete Wronskian (or Casoratian) satisfies
\begin{equation}
    (n+1)
    \left(
        L_n(\lambda)Q_{n+1}(\lambda)
        -
        L_{n+1}(\lambda)Q_n(\lambda)
    \right)
    =1,
    \qquad n\geq0.
    \label{eq:discrete-Wronskian}
\end{equation}
Indeed, the left-hand side is independent of $n$, as follows directly
from the three-term recurrence, and its value at $n=0$ is
\[
    L_0(\lambda)Q_1(\lambda)
    -L_1(\lambda)Q_0(\lambda)=1.
\]

The polynomials $Q_n$ also admit a useful integral representation.
Since the Laguerre polynomials are orthogonal on $\mathbb R_+$ with
respect to the measure $e^{-x}\,dx$, the corresponding polynomials of
the second kind can be written as
\begin{equation}\label{eq:Q-integral} 
    Q_n(\lambda)
    =
    \int_0^\infty
    \frac{L_n(\lambda)-L_n(x)}
         {x-\lambda}\,e^{-x}\,dx,
    \qquad n\geq {0}.
\end{equation}
Notice that the quotient appearing in \eqref{eq:Q-integral} is a
polynomial in both $x$ and $\lambda$, since
$L_n(\lambda)-L_n(x)$ vanishes for $x=\lambda$. Hence the right-hand
side is well defined for every $\lambda\in\mathbb C$ and defines an
entire polynomial of degree $n-1$.

Let \(a=(a(n))_{n\geq0}\) be an arbitrary complex sequence. Now, we study
the equation
\begin{equation*}
    (\lambda-H)b=a.
    \label{eq:nonhomogeneous-equation}
\end{equation*}
In coordinates, this equation becomes
\begin{equation*}
    (n+1)b(n+1)
    +(\lambda-2n-1)b(n)
    +n b(n-1)
    =a(n),
    \qquad n\geq0.
    \label{eq:nonhomogeneous-recurrence}
\end{equation*}
In particular, $
    b(1)=(1-\lambda)b(0)+a(0),$
and, for \(n\geq1\),
\begin{equation*}
    b(n+1)
    =
    \frac{2n+1-\lambda}{n+1}b(n)
    -\frac{n}{n+1}b(n-1)
    +\frac{a(n)}{n+1}.
    \label{eq:recursive-formula}
\end{equation*}
Thus, for each prescribed value of \(b(0)\), the equation has a
unique solution.

We now give an explicit representation of all its solutions.

\begin{theorem}\label{main1}
\label{thm:solution-Laguerre-equation}
Let \(\lambda\in\mathbb C\) and let
\(a=(a(n))_{n\geq0}\) be an arbitrary sequence. Then every solution of $
    (\lambda-H)b=a
$
is given by
\begin{equation}
    b(n)
    =
    cL_n(\lambda)
    +
    \sum_{j=0}^{n-1}
    \left(
        L_j(\lambda)Q_n(\lambda)
        -
        Q_j(\lambda)L_n(\lambda)
    \right)a(j),
    \qquad n\geq0,
    \label{eq:explicit-solution}
\end{equation}
where \(c\in\mathbb C\) is arbitrary and an empty sum is understood
to be zero. Moreover, \(c=b(0)\).
\end{theorem}

\begin{proof}
For \(0\leq j<n\), define
\[
    G_\lambda(n,j)
    :=
    L_j(\lambda)Q_n(\lambda)
    -
    Q_j(\lambda)L_n(\lambda).
\]
For fixed \(j\), the sequence \(n\mapsto G_\lambda(n,j)\) satisfies
the homogeneous recurrence for \(n\geq j+1\). Moreover,
\[
    G_\lambda(j,j)=0,
\]
and, by the Wronskian identity \eqref{eq:discrete-Wronskian},
\begin{equation}
    G_\lambda(j+1,j)
    =
    L_j(\lambda)Q_{j+1}(\lambda)
    -
    Q_j(\lambda)L_{j+1}(\lambda)
    =
    \frac{1}{j+1}.
    \label{eq:jump-condition}
\end{equation}

Define
\[
    b(n)
    :=
    cL_n(\lambda)
    +
    \sum_{j=0}^{n-1}G_\lambda(n,j)a(j).
\]
The homogeneous term \(cL_n(\lambda)\) is annihilated by
\(\lambda-H\). For each \(j\), the sequence
\[
    g_j(n)
    :=
    \begin{cases}
        0, & n\leq j,\\[1mm]
        G_\lambda(n,j), & n\geq j+1,
    \end{cases}
\]
satisfies
\[
    (\lambda-H)g_j=e_j,
\]
where \(e_j\) denotes the sequence having value \(1\) at the \(j\)-th
coordinate and value \(0\) elsewhere. Indeed, the only non-zero
contribution occurs at \(n=j\), and
\[
    (j+1)g_j(j+1)
    =
    (j+1)G_\lambda(j+1,j)
    =1.
\]
It follows that
\[
    (\lambda-H)b
    =
    \sum_{j=0}^{\infty}a(j)e_j
    =a.
\]

Conversely, if \(b_1\) and \(b_2\) are two solutions, then $
    (\lambda-H)(b_1-b_2)=0.
$
Then $b_1-b_2$ is a solution of the homogeneous equation (\ref{eq:homogeneous-equation}) and there exists
\(c\in\mathbb C\) such that
\[
    b_1(n)-b_2(n)=cL_n(\lambda).
\]
Hence \eqref{eq:explicit-solution} describes all solutions.
\end{proof}

\begin{remark} {\rm Formula \eqref{eq:explicit-solution} can also be written as
\begin{equation}
    b(n)
    =
    L_n(\lambda)
    \left(
        c-\sum_{j=0}^{n-1}Q_j(\lambda)a(j)
    \right)
    +
    Q_n(\lambda)
    \sum_{j=0}^{n-1}L_j(\lambda)a(j).
    \label{eq:variation-of-constants}
\end{equation}
This is the discrete variation-of-constants formula for the Laguerre
equation.
}
\end{remark}

Let
\[
    A(z):=\sum_{n=0}^{\infty}a(n)z^n,
    \qquad
    B(z):=\sum_{n=0}^{\infty}b(n)z^n
\]
be regarded either as formal power series or as analytic functions
wherever the corresponding series converge. A direct calculation
gives
\begin{equation*}
    \sum_{n=0}^{\infty}(Hb)(n)z^n
    =
    -(1-z)^2B'(z)+(1-z)B(z).
    \label{eq:H-generating-function}
\end{equation*}
Therefore, \((\lambda-H)b=a\) is equivalent to
$
    (1-z)^2B'(z)
    +(\lambda-1+z)B(z)
    =A(z).
    \label{eq:generating-differential-equation}
$
After division by \((1-z)^2\), we obtain
\begin{equation}
    B'(z)
    +
    \left(
        \frac{\lambda}{(1-z)^2}
        -\frac{1}{1-z}
    \right)B(z)
    =
    \frac{A(z)}{(1-z)^2}.
    \label{eq:normalized-generating-equation}
\end{equation}

An integrating factor is
\[
    \Phi_\lambda(z)
    :=
    (1-z)\exp\left(\frac{\lambda}{1-z}\right).
\]
Consequently,
\[
    \frac{d}{dz}
    \left[
        (1-z)e^{\lambda/(1-z)}B(z)
    \right]
    =
    \frac{e^{\lambda/(1-z)}}{1-z}A(z).
\]
Integrating from \(0\) to \(z\), we obtain
\begin{equation}
    B(z)
    =
    \frac{e^{-\lambda/(1-z)}}{1-z}
    \left[
        e^\lambda b(0)
        +
        \int_0^z
        \frac{e^{\lambda/(1-w)}}{1-w}A(w)\,dw
    \right].
    \label{eq:generating-solution}
\end{equation}
The homogeneous part of \eqref{eq:generating-solution} is
\[
    b(0)\frac{e^{-\lambda z/(1-z)}}{1-z}
    =
    b(0)\sum_{n=0}^{\infty}L_n(\lambda)z^n,
\]
in agreement with (\ref{eq:homogeneous-solution}).
Thus, formulas \eqref{eq:explicit-solution} and
\eqref{eq:generating-solution} give two equivalent descriptions of
all solutions of the discrete Laguerre equation
$
    (\lambda-H)b=a.
$

\section{The Laguerre operator on $\ell^p$}
\label{sec:Laguerre-lp}
\setcounter{theorem}{0}
\setcounter{equation}{0}

We now study the difference expression \(H\) and solve the equation $
    (\lambda-H)b=a $
on the sequence spaces
\(\ell^p\), where \(1\leq p\leq\infty\).
We write by $(H_p,D(H_p))$ the maximal realization of the discrete Laguerre
operator $H$ defined by (\ref{eq:discrete-Laguerre-operator}) on \(\ell^p\):
\begin{equation}
    D(H_p)
    :=
    \left\{
        b\in\ell^p:
        Hb\in\ell^p
    \right\},
    \qquad
    H_pb:=Hb.
    \label{eq:maximal-Laguerre-realization}
\end{equation}

\begin{proposition}
\label{prop:Hp-closed}
For every \(1\leq p\leq\infty\), the operator \(H_p\) defined by
\eqref{eq:maximal-Laguerre-realization} is closed. If \(1\leq p<\infty\),
then \(H_p\) is densely defined and  $(H_p)^*=H_{p'}$ with ${1\over p}+{1\over p'}=1$.
\end{proposition}

\begin{proof}
Suppose \((b_k)_{k\ge 1}\subset D(H_p)\), such that $
    b_k\rightarrow b$ and $
    H_pb_k\rightarrow c$
in \(\ell^p\). Convergence in \(\ell^p\) implies coordinatewise
convergence. Hence, for every \(n\geq0\),
\[
    b_k(n-1)\rightarrow b(n-1),\qquad
    b_k(n)\rightarrow b(n),\qquad
    b_k(n+1)\rightarrow b(n+1).
\]
Passing to the limit in
\[
    (H_pb_k)(n)
    =
    -(n+1)b_k(n+1)
    +(2n+1)b_k(n)
    -n b_k(n-1),
\]
we obtain
\[
    c(n)
    =
    -(n+1)b(n+1)
    +(2n+1)b(n)
    -n b(n-1)
    =(Hb)(n).
\]
Thus \(Hb=c\in\ell^p\), so \(b\in D(H_p)\) and \(H_pb=c\).
Therefore, \(H_p\) is closed.

If \(1\le p<\infty\), the space \(c_{00}\) of finitely supported sequences
is contained in \(D(H_p)\) and is dense in \(\ell^p\). Hence \(H_p\)
is densely defined. It is straightforward to check that $(H_p)^*=H_{p'}$ with ${1\over p}+{1\over p'}=1$.
\end{proof}

 For \(p=\infty\), the domain \(D(H_\infty)\) is not dense in
\(\ell^\infty\) as the next lemma shows.

\begin{lemma}
\label{lem:domain-H-infty}
Let the  maximal realization $(H_\infty, D(H_\infty))$ on $\ell^\infty$.
Then $D(H_\infty)\subseteq\mathcal E,$
where
\[
    \mathcal E
    :=
    \left\{
        a\in\ell^\infty:
        a(n+1)-a(n)\rightarrow0
    \right\}.
\]
Since $\mathcal E$ is a proper closed subspace in $\ell^\infty$, we conclude that $H_\infty$ is not densely defined.
\end{lemma}

\begin{proof}
Let $a\in D(H_\infty)$ and put
\[
    d_n:=a(n)-a(n-1),\qquad n\geq1.
\]
Since $
    (Ha)(n)
    =n d_n-(n+1)d_{n+1},$
if we write $b=Ha\in\ell^\infty$, then
$$
    (n+1)d_{n+1}-nd_n=-b(n).
    \label{eq:weighted-difference}
$$
In particular, setting $
    c_n:=nd_n,$
we obtain
$
    c_{n+1}-c_n=-b(n),
$
and therefore
\begin{equation}
    |c_{n+1}-c_n|\leq \|b\|_\infty,
    \qquad n\geq1.
    \label{eq:c-Lipschitz}
\end{equation}

On the other hand, since $a\in\ell^\infty$, the partial sums of
$(d_n)$ are uniformly bounded:
\begin{equation}
    \left|\sum_{k=m+1}^{n}d_k\right|
    =
    |a(n)-a(m)|
    \leq 2\|a\|_\infty,
    \qquad n>m.
    \label{eq:d-partial-sums}
\end{equation}

We claim that these two properties imply
\[
    d_n=\frac{c_n}{n}\rightarrow0.
\]
Suppose, to the contrary, that this is false. Then there exist
$\varepsilon>0$ and a subsequence $n_j\to\infty$ such that $
    |d_{n_j}|\geq\varepsilon,
$
or equivalently,
$
    |c_{n_j}|\geq\varepsilon n_j, 
$ for all $(n_j)_{j\ge 1}.$
Let $M:=\|b\|_\infty.$
Assume first that $M>0$ and choose
\[
    0<\delta<\frac{\varepsilon}{4M}.
\]
For every integer $k$ satisfying
\[
    |k-n_j|\leq\delta n_j,
\]
estimate \eqref{eq:c-Lipschitz} gives
\[
    |c_k-c_{n_j}|
    \leq M|k-n_j|
    \leq M\delta n_j
    <\frac{\varepsilon}{4}n_j.
\]
Hence $c_k$ remains in a fixed disc of center $c_{n_j}$ and radius comparable with $n_j$. More precisely, if
\[
    \omega_j:=\frac{\overline{c_{n_j}}}{|c_{n_j}|},
\]
then
\[
    \Re(\omega_j c_k)
    \geq
    |c_{n_j}|-|c_k-c_{n_j}|
    \geq\frac{3\varepsilon}{4}n_j.
\]
Since $k\leq(1+\delta)n_j$, it follows that
\[
    \Re(\omega_j d_k)
    =
    \frac{\Re(\omega_j c_k)}{k}
    \geq
    \frac{3\varepsilon}{4(1+\delta)}
\]
throughout this interval. Consequently,
$$
    \left|
       \sum_{k=n_j}^{n_j+\lfloor\delta n_j\rfloor}d_k
    \right|
    \geq
    \Re\left(
       \omega_j
       \sum_{k=n_j}^{n_j+\lfloor\delta n_j\rfloor}d_k
    \right)\geq
    \frac{3\varepsilon}{4(1+\delta)}
    \bigl(\lfloor\delta n_j\rfloor+1\bigr).
$$
The right-hand side tends to infinity as $j\to\infty$. This
contradicts \eqref{eq:d-partial-sums}, according to which
\[
    \left|
       \sum_{k=n_j}^{n_j+\lfloor\delta n_j\rfloor}d_k
    \right|
    \leq2\|a\|_\infty.
\]

If $M=0$, then \eqref{eq:weighted-difference} implies that $c_n$ is
constant, and therefore
\[
    d_n=\frac{c_1}{n}\rightarrow0.
\]

Thus, in all cases, $
    d_n=a(n)-a(n-1)\rightarrow0,$
i.e.,  $a\in\mathcal E$.

It is straightforward to check that $\mathcal E$ is a closed subspace in $\ell^\infty$ and $u=((-1)^n)_{n\ge 0}\not \in \mathcal E.$
\end{proof}

We next introduce a sequence of functions of the second kind $(\mathcal Q_n)_{n\ge 0}.$

\begin{lemma}\label{part} Take $\lambda\in\mathbb C\setminus[0,\infty).$ We introduce
$$ \mathcal Q_n(\lambda)
    :=
    \int_0^\infty
    \frac{L_n(x)}{x-\lambda}e^{-x}\,dx.
    $$
    
    \begin{itemize}

    \item[(i)]  $\mathcal Q_n(\lambda)
    =
    L_n(\lambda)\mathcal Q_0(\lambda)-Q_n(\lambda).$
\item[(ii)]
    $
L_n\mathcal Q_{j}
-
L_{j}\mathcal Q_n
=
L_{j}Q_n-L_nQ_{j}, 
$ for $n,j\ge 0.$
    \item[(iii)] $(n+1)
    \left(
       L_n(\lambda)\mathcal Q_{n+1}(\lambda)
       -L_{n+1}(\lambda)\mathcal Q_n(\lambda)
    \right)
    =-1.$
    \item[(iv)] $\mathcal Q_n(\lambda)
=
n!\,U(n+1,1,-\lambda),
$
where \(U\) denotes Tricomi's confluent hypergeometric function (\cite[Chapter VI]{MOS}).
    \item[(v)] $
    \mathcal Q_n(\lambda)
=
\sqrt{\pi}\,e^{-\lambda/2}
(-\lambda)^{-1/4}
n^{-1/4}
e^{-2\sqrt{-\lambda}\sqrt n}
\left(1+O(n^{-1/2})\right),$ when $ n\to\infty.$

\end{itemize}
\end{lemma}
\begin{proof}

\noindent (i) Take \(\lambda\in\mathbb C\setminus[0,\infty)\). Hence, for \(n\geq1\),
$$
\begin{aligned}
\lambda\mathcal Q_n(\lambda)
&=
\int_0^\infty
\frac{\lambda L_n(x)}{x-\lambda}e^{-x}\,dx\\
&=
\int_0^\infty
\frac{xL_n(x)}{x-\lambda}e^{-x}\,dx
-
\int_0^\infty L_n(x)e^{-x}\,dx=\int_0^\infty
\frac{xL_n(x)}{x-\lambda}e^{-x}\,dx.
\end{aligned}
$$
Then we obtain
$
(n+1)\mathcal Q_{n+1}(\lambda)
-
(2n+1-\lambda)\mathcal Q_n(\lambda)
+
n\mathcal Q_{n-1}(\lambda)
=0.
$
Thus \((\mathcal Q_n(\lambda))_{n\geq0}\) satisfies the homogeneous Laguerre recurrence for \(n\geq1\).

On the other hand,
$
L_0(\lambda)=1,
$
and therefore the identity is trivially true for \(n=0\). Moreover, $
\mathcal Q_1(\lambda)=
L_1(\lambda)\mathcal Q_0(\lambda)-1.
$
Since \(Q_0(\lambda)=0\) and \(Q_1(\lambda)=1\), the sequences
$
\mathcal Q_n(\lambda)$ and $
L_n(\lambda)\mathcal Q_0(\lambda)-Q_n(\lambda)
$
have the same initial values and satisfy the same second-order recurrence. Hence
$$
\mathcal Q_n(\lambda)
=
L_n(\lambda)\mathcal Q_0(\lambda)-Q_n(\lambda),
\qquad n\geq0.
$$

\noindent (ii) By (i),
$$
L_n\mathcal Q_{j}
-
L_{j}\mathcal Q_n
=
L_n\bigl(L_{j}\mathcal Q_0-Q_{j}\bigr)
-
L_{j}\bigl(L_n\mathcal Q_0-Q_n\bigr)
=
L_{j}Q_n-L_nQ_{j}, \qquad n,j\ge 0.
$$
\noindent (iii) We apply (ii) and  the Wronskian identity (\ref{eq:discrete-Wronskian}) to get the equality.

\noindent (iv) To prove this assertion, assume first that \(\Re\lambda<0\). Using the Laplace transform
$$
\int_0^\infty e^{-sx}L_n(x)\,dx
=
\frac{(s-1)^n}{s^{n+1}},
\qquad \Re s>0,
$$
and Fubini's theorem gives
$$
\mathcal Q_n(\lambda)
=
\int_0^\infty e^{\lambda t}
\left(
\int_0^\infty e^{-(1+t)x}L_n(x)\,dx
\right)dt=
\int_0^\infty
e^{\lambda t}\frac{t^n}{(1+t)^{n+1}}\,dt.
$$
Then $
\mathcal Q_n(\lambda)
=
n!\,U(n+1,1,-\lambda),
$
where \(U\) denotes Tricomi's confluent hypergeometric function, see \cite[Section 6.5.2]{MOS}. The estimation of item (v) is given in \cite[Section 6.5.8]{MOS}.
The expansion extends analytically to
\(\lambda\in\mathbb C\setminus[0,\infty)\) and is locally uniform on compact subsets of this domain.
    \end{proof}

\begin{theorem}
\label{thm:Laguerre-direct-solvability}
Let $1\leq p\leq\infty$ and let $\lambda\in\mathbb C\setminus[0,\infty)$. Then, for every $a\in\ell^p$, the equation
\[
(\lambda-H)b=a
\]
has a unique solution $b\in\ell^p$, given explicitly by
\[
b(n)=-\mathcal Q_n(\lambda)\sum_{j=0}^{n-1}L_j(\lambda)a(j)
-L_n(\lambda)\sum_{j=n}^{\infty}\mathcal Q_j(\lambda)a(j),\qquad n\geq0.
\]
Moreover, there exists $C_{\lambda,p}>0$ such that
$\|b\|_p\leq C_{\lambda,p}\|a\|_p$; in particular,
$\mathbb C\setminus[0,\infty)\subseteq\rho(H_p)$.
\end{theorem}

\begin{proof}
Let $
\lambda\in\mathbb C\setminus[0,\infty)
$ and \(a=(a(n))_{n\ge0}\in \ell^p\) for $1\le p\le \infty.$ The solution of equation $(\lambda-H)b=a$ is given in Theorem~\ref{main1} by
\begin{eqnarray*}
    b(n)
    &=&
    cL_n(\lambda)
    +
    \sum_{j=0}^{n-1}
    \left(
        L_j(\lambda)Q_n(\lambda)
        -
        Q_j(\lambda)L_n(\lambda)
    \right)a(j)\\
    &=&
 cL_n(\lambda)
    +
    \sum_{j=0}^{n-1}
    \left(
   L_n(\lambda)\mathcal Q_{j}(\lambda)
-
L_{j}(\lambda)\mathcal Q_n(\lambda)\right)a(j)
\end{eqnarray*}
where we apply Lemma \ref{part} (ii). We now choose the constant \(c\) so as to eliminate the non-admissible \(L_n(\lambda)\)-component. Namely, set 
\begin{equation}
c=-\sum_{j=0}^{\infty}\mathcal Q_j(\lambda)a(j),
\label{eq:c-choice}
\end{equation}
which converges by Lemma \ref{part} (v). Consequently
\begin{equation*}
b(n)= -\mathcal Q_n(\lambda)\sum_{j=0}^{n-1}L_j(\lambda)a(j)
-
L_n(\lambda)\sum_{j=n}^{\infty}\mathcal Q_j(\lambda)a(j), \qquad n\geq0.
\end{equation*}
Thus the solution is represented by the Green kernel
$$
b(n)=\sum_{j=0}^{\infty}G_\lambda(n,j)a(j),\qquad n\geq0,
$$
where
\begin{equation*}
G_\lambda(n,j)=-
\begin{cases}
\mathcal Q_n(\lambda)L_j(\lambda),&0\le j<n,\\
L_n(\lambda)\mathcal Q_j(\lambda),&j\ge n.
\end{cases}
\end{equation*}

We next use the asymptotic behaviour of the two independent solutions. Fix the branch of the square root such that
$
\Re\sqrt{-\lambda}>0.
$
More precisely, on every compact subset
$$
K\subset\mathbb C\setminus[0,\infty)
$$
there exist constants \(C_K,c_K>0\) such that
\begin{eqnarray*}
|\mathcal Q_n(\lambda)L_j(\lambda)|
&\le&
C_K(1+n)^{-1/4}(1+j)^{-1/4}
e^{-c_K(\sqrt n-\sqrt j)},
\qquad j<n,\\
|L_n(\lambda)\mathcal Q_j(\lambda)|
&\le&
C_K(1+n)^{-1/4}(1+j)^{-1/4}
e^{-c_K(\sqrt j-\sqrt n)},
\qquad j\ge n,
\end{eqnarray*}
where we have applied \eqref{planche} and Lemma~\ref{part}(v).
Therefore,
\begin{equation}
|G_\lambda(n,j)|
\le
C_K
(1+n)^{-1/4}(1+j)^{-1/4}
e^{-c_K|\sqrt n-\sqrt j|}.
\label{eq:Green-estimate}
\end{equation}

The apparent weakness of the exponential decay in the variable
\(\sqrt n\) is compensated by the factor
\((1+n)^{-1/4}(1+j)^{-1/4}\). Indeed, writing
\(j=n+m\) and considering first \(|m|\lesssim n\), we have
$$
|\sqrt{n+m}-\sqrt n|
=
\frac{|m|}{\sqrt{n+m}+\sqrt n}
\asymp
\frac{|m|}{\sqrt n},
$$
whereas
$
(1+n)^{-1/4}(1+j)^{-1/4}
\asymp n^{-1/2}.
$
From the estimate of the Green kernel (\ref{eq:Green-estimate}), we obtain

$$
\sup_{n\geq0}\sum_{j=0}^{\infty}|G_\lambda(n,j)|, 
\,\,
\sup_{j\geq0}\sum_{n=0}^{\infty}|G_\lambda(n,j)|\leq C_\lambda<\infty,
$$
for certain $C_\lambda >0.$
Hence the operator
$$
R_\lambda a(n):=\sum_{j=0}^{\infty}G_\lambda(n,j)a(j)
$$

is bounded both on \(\ell^\infty\) and on \(\ell^1\). Indeed
\begin{eqnarray*}
\|R_\lambda a\|_\infty
&\leq&
\left(\sup_{n\geq0}\sum_{j=0}^{\infty}|G_\lambda(n,j)|\right)
\|a\|_\infty
\leq C_\lambda\|a\|_\infty,\\
\|R_\lambda a\|_1
&\leq&
\sum_{j=0}^{\infty}|a(j)|
\sum_{n=0}^{\infty}|G_\lambda(n,j)|
\leq C_\lambda\|a\|_1.
\end{eqnarray*}
Therefore, by the Riesz--Thorin interpolation theorem,
$$
\|R_\lambda a\|_p\leq C_\lambda\|a\|_p,
\qquad 1\leq p\leq\infty.
$$
Consequently, the sequence defined by the Green representation belongs to \(\ell^p\) whenever \(a\in\ell^p\).

It remains to prove uniqueness. If
$
(\lambda-H)b=0,
$ then every solution is of the form
$
b(n)=cL_n(\lambda).
$
Since
$$
|L_n(\lambda)|
\asymp
n^{-1/4}
\exp\!\left(2\Re\sqrt{-\lambda}\,\sqrt n\right)
$$
and \(\Re\sqrt{-\lambda}>0\), see (\ref{planche}), we have
$
(L_n(\lambda))_{n\ge0}\notin\ell^p$ for  $(1\le p\le\infty)$.
Hence \(c=0\), and the solution is unique.

We have therefore obtained directly, 
$
\lambda-H:\mathcal D(H_p)\longrightarrow\ell^p
$
as a bijection with bounded inverse, $
(\lambda-H_p)^{-1}$ for $\lambda \in \C\setminus[0,\infty)$, i.e.,
$
\mathbb C\setminus[0,\infty)
\subseteq\rho(H_p), $ for $ 1\le p\le\infty.
$
\end{proof}

\begin{remark}{\rm For $\lambda\in \C\setminus[0,\infty) $, note that
\begin{equation}\label{repres}
G_\lambda(n,j)=\int_0^\infty
    L_n(x)L_j(x){e^{-x}\over \lambda-x}\,dx
\end{equation}
This integral representation of the Green kernel follows directly from the orthogonality of the Laguerre polynomials. Indeed, subtracting \(L_{\min\{n,j\}}(\lambda)\) from \(L_{\min\{n,j\}}(x)\) and dividing by \(x-\lambda\) yields a polynomial of degree strictly less than \(\max\{n,j\}\). Its integral against \(L_{\max\{n,j\}}(x)e^{-x}\) therefore vanishes by orthogonality. Using the definition of \(\mathcal Q_n(\lambda)\), we obtain the equality.
}\end{remark}

Finally, we determine the point, approximate point, continuous,
residual, and essential spectra of the maximal Laguerre operator
\(H_p\) on \(\ell^p\), where \(1\leq p\leq\infty\).

\begin{theorem} \label{spectrum} Let $1\le p\le\infty$ and let $(H_p,D(H_p))$ be the closed operator defined in (\ref{eq:maximal-Laguerre-realization}). Then $\sigma({H}_p)=[0, \infty)$. In particular, the following spectral decomposition holds. 
\begin{itemize}
\item[(i)]$\sigma_{p}({H}_p)=\emptyset$ for $1\le p\le 4$; $\sigma_{p}({H}_p)=(0,\infty)$ for $4<p<\infty$ and $\sigma_{p}({H}_\infty)=[0,\infty)$.
\item[(ii)]$\sigma_{ap}({H}_p)=[0, \infty)$ for $1\le p\le\infty.$
\item[(iii)]$\sigma_{r}({H}_1)= [0,\infty)$;  $\sigma_{r}({H}_p)= (0,\infty)$ for $1<p<{4\over 3}$ and $\sigma_{r}(H_p)=\emptyset$ for ${4\over 3}\le p\le \infty.$
\item[(iv)]$\sigma_{ess}({H}_p)= [0, \infty)$ for $1\le p\le\infty.$
\end{itemize}
\end{theorem}

\begin{proof} By Theorem~\ref{thm:Laguerre-direct-solvability}, $\sigma(H_p)\subset[0,\infty).$
(i) Recall that every solution of
$ H_pb=xb,$
satisfying the left boundary condition \(b(-1)=0\) is a scalar
multiple of
$(L_n(x))_{n\geq0}, 
$
see (\ref{eq:homogeneous-solution}). For every fixed \(x>0\), the Plancherel--Rotach asymptotic formula (\ref{eq:Laguerre-asymptotic-positive}) implies that
\begin{equation*}
    (L_n(x))_{n\geq0} \in\ell^p
    \quad\Longleftrightarrow\quad
    p>4,
    \qquad x>0.
\end{equation*}
At \(x=0\), $
    L_n(0)=1,$ for  $n\geq0,$
and hence $(L_n(0))_{n\geq0}\in\ell^\infty,$ and 
    $(L_n(0))_{n\geq0}\notin\ell^p $ {for } $1\le p<\infty$.

\noindent (ii) Let $\varphi\in C_c^\infty(\mathbb R)$ be a nonzero function with
$0\leq\varphi\leq1$, and define logarithmic cut-off functions by
\[
    a_R(n)
    :=
    \varphi\left(\frac{\log(n+1)}{\log R}\right),
    \qquad R>1.
\]
Set $
    v_R(n):=a_R(n)L_n(x)$ for some $x>0.$
Since $v_R$ has finite support, $v_R\in D(H_p)$. Note that 
\[
\begin{split}
    ((H_p-x)v_R)(n)
    ={}&
    -(n+1)
    \bigl(a_R(n+1)-a_R(n)\bigr)L_{n+1}(x)
    \\
    &{}
    -n
    \bigl(a_R(n-1)-a_R(n)\bigr)L_{n-1}(x).
\end{split}
\]
By the mean value theorem, $\exists C >0$ such that
\[
    (n+1)|a_R(n+1)-a_R(n)|
    \leq\frac{C}{\log R}, \qquad 
    n|a_R(n)-a_R(n-1)|
    \leq\frac{C}{\log R}.
\]
Consequently,
\[
    |((H_p-x)v_R)(n)|
    \leq
    \frac{C}{\log R}
    \bigl(
        |L_{n+1}(x)|+|L_{n-1}(x)|
    \bigr)
\]
on the support of the cut-off.

For $1\leq p<4$, the Plancherel--Rotach formula (\ref{eq:Laguerre-asymptotic-positive}) for $x>0$ implies the 
mean estimate
\[
    \sum_{n\leq N}|L_n(x)|^p
    \asymp
    N^{1-p/4},\qquad \sum_{n\leq N}|L_n(x)|^4
    \asymp\log N.
    \qquad N\to\infty.
\]
Therefore, choosing the cut-off function $\varphi$ so that it is
identically one on a nonempty compact subinterval of its support,
the preceding estimates imply
\[
    \frac{\|(H_p-x)v_R\|_p}{\|v_R\|_p}
    \leq\frac{C_{p,x}}{\log R}
    \longrightarrow0,
    \qquad R\to\infty,
\]
for every $1\leq p\leq4$.

Hence, setting $\displaystyle{
    w_R:=\frac{v_R}{\|v_R\|_p},}$
we have
$
    \|w_R\|_p=1
$
and
$
    \|(H_p-x)w_R\|_p\longrightarrow0.
$
Thus
\[
    (0,\infty)\subset\sigma_{\mathrm{ap}}(H_p),
    \qquad 1\leq p\leq4.
\]
In the case that  $4<p<\infty$, by item (i),
$
(0, \infty) \subset \sigma_{p}(H_p)
    \subseteq\sigma_{\mathrm{ap}}(H_p).
$

It remains to consider $x=0$. We consider 
the constant sequence  $
    u_0=(1,1,\ldots)
$ which 
is a formal solution of $
    Hu_0=0.$
Although $u_0\notin\ell^p$ for $p<\infty$, we may apply the same
logarithmic cut-off argument. Namely, putting
$
    v_R(n):=a_R(n),
$
we obtain $
    (H_pv_R)(n)
    =
    -(n+1)\bigl(a_R(n+1)-a_R(n)\bigr)
    -n\bigl(a_R(n-1)-a_R(n)\bigr).
$
Thus
\[
    |(H_pv_R)(n)|
    \leq\frac{C}{\log R}
\]
on the transition region of the cut-off. Comparing the size of
this region with the region on which $a_R=1$, we obtain
\[
    \frac{\|H_pv_R\|_p}{\|v_R\|_p}
    \longrightarrow0.
\]
and $
    0\in\sigma_{\mathrm{ap}}(H_p).$ We conclude that 
    $[0,\infty)= \sigma_{\mathrm{ap}}(H_p)$ for $1\le p\le \infty.$

\noindent{ (iii)}  We apply \cite[Proposition IV.1.12]{En-Na-00} to get that $\sigma_{r}(H_p)= \sigma_{p}(H_{p'})\setminus\sigma_{p}(H_p)$ for $1\le p<\infty.$ As $\sigma_{p}(H_\infty)=[0,\infty)=\sigma(H_\infty)$, we conclude that $\sigma_{r}(H_\infty)=\emptyset.$

\noindent{ (iv)} By \cite[Th. I.3.25]{Ed} the elements which are accumulation points of $\sigma(H_p)$ and $\rho(H_p)$ at the same time belong to $\sigma_{ess}(H_p)$ and hence $[0,\infty)=\sigma_{ess}(H_p)$ for $1\le p\le \infty.$ 

\end{proof}
\begin{remark}{\rm  As  
    $\sigma(H_p)
    =
    \sigma_{p}(H_p)
    \,\dot\cup\,
    \sigma_{c}(H_p)
    \,\dot\cup\,
    \sigma_{r}(H_p)=[0,\infty)$, we present in the next table this spectral decomposition:

\begin{equation*}
\begin{array}{c|c|c|c}
 p
 &\sigma_{p}(H_p)
 &\sigma_{c}(H_p)
 &\sigma_{r}(H_p)
 \\ \hline
 p=1
 &\varnothing
 &\varnothing
 &[0,\infty)
 \\[1mm]
 1<p<\frac43
 &\varnothing
 &\{0\}
 &(0,\infty)
 \\[1mm]
 \frac43\leq p\leq4
 &\varnothing
 &[0,\infty)
 &\varnothing
 \\[1mm]
 4<p<\infty
 &(0,\infty)
 &\{0\}
 &\varnothing
 \\[1mm]
 p=\infty
 &[0,\infty)
 &\varnothing
 &\varnothing
\end{array}
\end{equation*}

In the Hilbert space case $p=2$, the operator $H_2$ is formally symmetric
and positive. More precisely, the quadratic form associated with $H_2$ is
\[
 \mathcal E(a,a)=\langle H_2a,a\rangle_{\ell^2}=
 \sum_{n=0}^{\infty}
 (n+1)|a(n+1)-a(n)|^2,
\]
for $a\in D(H_2).$

}
\end{remark}
 
As the operator $(H_\infty,D(H_\infty))$ is not densely defined on $\ell^\infty$, see Lemma \ref{lem:domain-H-infty}, it seems natural to consider the maximal realization  of the discrete
Laguerre operator $H$,  defined in (\ref{eq:discrete-Laguerre-operator}), on the closed subspace $(c_0, \Vert \quad \Vert_\infty)$. We denote this maximal realization by $(H_0,D(H_0))$, where
$ D(H_{0})
    :=
    \{a\in c_0:Ha\in c_0\}.$  The proof of the following theorem runs parallel to some parts of Theorem \ref{spectrum}.

\begin{theorem}
Let $(H_{0},D(H_0))$ be the maximal realization on $c_0$ of the discrete
Laguerre operator $H$.
Then $H_{0}$ is a closed and densely defined operator on $c_0$,
and $
    \sigma(H_{0})=[0,\infty).$
More precisely,
\begin{itemize}
\item[(i)]$\sigma_{p}({H}_0)=(0,\infty)$.
\item[(ii)]$\sigma_{ap}({H}_0)=[0, \infty)$.
\item[(iii)]$\sigma_{r}({H}_0)= \emptyset$.
\item[(iv)]$\sigma_{ess}({H}_0)= [0, \infty)$.
\end{itemize}

\end{theorem}

\section{The Laguerre heat semigroup on $\ell^p$}
\setcounter{theorem}{0}
\setcounter{equation}{0}

In this section we study the discrete Laguerre heat semigroup. On $c_0$ and on $\ell^p$ for $1\le p<\infty$, it is a $C_0$-semigroup generated by $-H_0$ and $-H_p$, respectively; on $\ell^\infty$ it is naturally considered as a weak-$*$ continuous semigroup. The discrete Laguerre operator and the closely related kernels arising from its Schrödinger evolution were introduced in \cite{Kos1} and later  studied in
\cite{KKG,Kos2,li}.

 \begin{definition}\label{kernelK}
Let $z\in \C\setminus\{-1\}$. For \(n,m\in\mathbb N_0\), we define the discrete Laguerre kernel
\[
K_z(n,m)
=
\frac{1}{(1+z)^{n+m+1}}
\sum_{j=0}^{\min\{n,m\}}
\binom{n}{j}\binom{m}{j}
z^{\,n+m-2j}.
\]
\end{definition}

For fixed \(n,m\), the mapping $
z\mapsto K_z(n,m)
$
is a rational function, and hence it is holomorphic on
\(\mathbb C\setminus\{-1\}\). For $z=1,$ Vandermonde's identity  yields
\[
K_1(n,m)
=
\frac{1}{2^{n+m+1}}
\binom{n+m}{n}, \qquad n,m\in\mathbb N_0.
\]

In the next proposition we present some properties for the kernel $K_z$ for complex values of $z$  which extend some known equalities for $z\in i\R$, see for example \cite[Theorem 2.1]{Kos1}.

\begin{proposition}\label{properti}
Let $z\in \C\setminus\{-1\}$. Then the discrete
Laguerre kernel \(K_z=(K_z(n,m))_{n,m\geq0}\) has the following
properties.

\begin{enumerate}

\item[(i)]  For every \(n,m\in\mathbb N_0\),
$
K_z(n,m)=K_z(m,n)
$
and $
\overline{K_z(n,m)}
=
K_{\overline z}(n,m).
$

\item[(ii)] 
For every \(n\in\mathbb N_0\),
\[
\sum_{m=0}^{\infty}K_z(n,m)w^m
=
\frac{\bigl(z+(1-z)w\bigr)^n}
     {\bigl(1+z-zw\bigr)^{n+1}},\qquad 
|w|<\left|\frac{1+z}{z}\right|,\quad z\ne0.
\]
For $z=0$, the generating function is $w^n$ and is entire.
\item[(iii)]
If $m\geq n$ and $z\ne1$, then \[
K_z(n,m)
=
\frac{z^{m-n}(1-z)^n}{(1+z)^{m+1}}
P_n^{(m-n,0)}
\left(\frac{1+z^2}{1-z^2}\right),
\]
where $P_n^{(\alpha,\beta)}$ denotes the Jacobi polynomial of degree
$n$ with parameters $\alpha,\beta$. At $z=1$ the formula is interpreted by continuity.

\item[(iv)] 
For $\Re z>0$ and  every \(n, m \in\mathbb N_0\),
\[
\sum_{m=0}^{\infty}K_z(n,m)=\sum_{n=0}^{\infty}K_z(n,m)=1.
\]
Moreover, the series are absolutely convergent.

\item[(v)] For 
    $\Re z>-\frac{1}{2}$ and fixed $m\in\mathbb N_0$, 
$
    \bigl(K_z(n,m)\bigr)_{n\geq0}\in\ell^p,$
    for  $1\leq p\leq\infty.$

\item[(vi)] 
If $ z,w\in \C^+$ then
\[
\sum_{k=0}^{\infty}
K_z(n,k)K_w(k,m)
=
K_{z+w}(n,m),
\qquad n,m\in\mathbb N_0.
\]

\end{enumerate}
\end{proposition}

\begin{proof} (i)
The symmetry and conjugation property follow immediately from the combinatorial expression. To prove \({\rm(ii)}\), summing the explicit kernel with respect to
\(m\) for $z\ne0$ gives
\begin{eqnarray*}
\sum_{m=0}^{\infty}K_z(n,m)w^m&=&
\frac{z^n}{(1+z)^{n+1}}
\sum_{j=0}^{n}
\binom{n}{j}z^{-2j}
\sum_{m=j}^{\infty}
\binom{m}{j}
\left(\frac{zw}{1+z}\right)^m
\\
&=&
\frac{z^n}{(1+z)^{n}(1+z-zw)}
\sum_{j=0}^{n}
\binom{n}{j}
\left(\frac{w}{z(1+z-zw)}\right)^j
\\
&=&
\frac{z^n}{(1+z)^{n}(1+z-zw)}
\left(
1+\frac{w}{z(1+z-zw)}
\right)^n=
\frac{\bigl(z+(1-z)w\bigr)^n}
     {\bigl(1+z-zw\bigr)^{n+1}}.
\end{eqnarray*}
Note that the nearest singularity in the \(w\)-variable is
$
w=\frac{1+z}{z},
$
so the radius of convergence is
$
R_z=\left|\frac{1+z}{z}\right|.
$
Moreover $
|1+z|^2-|z|^2=1+2\Re z>0,$
and hence \(R_z>1\) whenever $z\in \C^+$. We may therefore put \(w=1\)
in (ii) obtaining the first equality in (iv).
Since \(w=1\) lies strictly inside the disk of convergence, this series
is absolutely convergent. The corresponding column identity follows
from symmetry.

\noindent (iii)
Assume that $m\geq n$. We use the following standard explicit
representation of the Jacobi polynomials (see
\cite[(4.3.2)]{Szego}):
\[
P_n^{(m-n,0)}(x)
=
\sum_{j=0}^{n}
\binom{m}{j}\binom{n}{j}
\left(\frac{x-1}{2}\right)^{n-j}
\left(\frac{x+1}{2}\right)^j.
\]
Consequently,
\begin{eqnarray*}
P_n^{(m-n,0)}
\left(\frac{1+z^2}{1-z^2}\right)
&=&
\sum_{j=0}^{n}
\binom{m}{j}\binom{n}{j}
\left(\frac{z^2}{1-z^2}\right)^{n-j}
\left(\frac{1}{1-z^2}\right)^j
\\
&=&
\frac{1}{(1-z^2)^n}
\sum_{j=0}^{n}
\binom{n}{j}\binom{m}{j}
z^{2n-2j}.
\end{eqnarray*}
It follows that
\[
K_z(n,m)
=
\frac{z^{m-n}(1-z^2)^n}
     {(1+z)^{n+m+1}}
P_n^{(m-n,0)}
\left(\frac{1+z^2}{1-z^2}\right), 
\]
and the claim is proved. Note that
the singularity at $z=1$ is removable, and the identity extends to
$z=1$ by continuity.

\noindent (v)
Fix $m\in\mathbb N_0$. For $z=0$ the assertion follows from $K_0(n,m)=\delta_{n,m}$, and for $z=1$ it follows from the Vandermonde formula above. Assume henceforth that $z\ne0,1$. By the symmetry of the kernel, $
    K_z(n,m)=K_z(m,n).$
For $n\geq m$, the Jacobi representation given in (iii) implies that 
\[
K_z(m,n)
=
\frac{z^{n-m}(1-z)^m}{(1+z)^{n+1}}
P_m^{(n-m,0)}
\left(\frac{1+z^2}{1-z^2}\right).
\]

Since $m$ is fixed, the Jacobi polynomial grows at most polynomially
in $n$. Hence, for some $C_{m,z}>0$,
\[
    |K_z(n,m)|
    \leq C_{m,z}(1+n)^m
    \left|\frac{z}{1+z}\right|^n .
\]
Since
\[
    \Re z>-\frac12
    \quad\Longleftrightarrow\quad
    \left|\frac{z}{1+z}\right|<1,
\]
the right-hand side decays exponentially. Therefore $
    \bigl(K_z(n,m)\bigr)_{n\geq0}\in\ell^p,$ for $1\leq p\leq\infty.$

\noindent (vi) Set
\[
C_{z,w}(n,m)
:=
\sum_{k=0}^{\infty}K_z(n,k)K_w(k,m).
\]
For $|u|$ and $|v|$ sufficiently small, its double generating
function is
\begin{eqnarray*}
\sum_{n,m\geq0}C_{z,w}(n,m)u^nv^m
&=&
\sum_{k=0}^{\infty}
\left(\sum_{n=0}^{\infty}K_z(n,k)u^n\right)
\left(\sum_{m=0}^{\infty}K_w(k,m)v^m\right)\\
&=&
\frac{1}
{(1+z-zu)(1+w-wv)}
\sum_{k=0}^{\infty}
\left(
\frac{
(z+(1-z)u)(w+(1-w)v)
}{
(1+z-zu)(1+w-wv)
}
\right)^k.
\end{eqnarray*}
The geometric series converges in a neighborhood of $(u,v)=(0,0)$.
Indeed, at $(0,0)$ its ratio is $
\left|\frac{zw}{(1+z)(1+w)}\right|<1 $
because $ z,w\in \C^+$. Summing the geometric series gives
$$
\sum_{n,m\geq0}C_{z,w}(n,m)u^nv^m=
\frac{1}{
(1+z-zu)(1+w-wv)
-
(z+(1-z)u)(w+(1-w)v)
}.
$$
A direct computation yields
\begin{eqnarray*}
&(1+z-zu)(1+w-wv)
-
(z+(1-z)u)(w+(1-w)v)
\\
&\qquad
=
1+z+w-(z+w)(u+v)+(z+w-1)uv.
\end{eqnarray*}
Therefore,
\[
\sum_{n,m\geq0}C_{z,w}(n,m)u^nv^m
=
\frac{1}{
1+z+w-(z+w)(u+v)+(z+w-1)uv
}.
\]
On the other hand, the double generating function of $K_{z+w}$ is
\[
\sum_{n,m\geq0}K_{z+w}(n,m)u^nv^m
=
\frac{1}{
1+z+w-(z+w)(u+v)+(z+w-1)uv
}.
\]
Hence, by uniqueness of the coefficients of a power series,
\[
C_{z,w}(n,m)=K_{z+w}(n,m),
\]
which proves the assertion.
\end{proof}
\begin{remark} {\rm When \(z=t>0\), $K_t(n,m)$ are positive numbers and  the matrix  \(K_t\) is a positive doubly stochastic kernel. 

On the imaginary axis the argument of the Jacobi polynomial given in (iii)
belongs to its natural interval of orthogonality $[-1,1]$. This
representation is therefore especially suitable for obtaining
estimates of the kernel $K_{it}(n,m)$ from known uniform estimates
for Jacobi polynomials. For $t=0$, the identity is understood by
continuity and yields $
K_0(n,m)=\delta_{n,m}.
$

The semigroup identity given in (vi)
extends to all $z,w\in\mathbb C\setminus\{-1\}$ satisfying $|zw|<|1+z|\,|1+w|.$ In particular 
\[
    \sum_{k=0}^{\infty}K_{it}(n,k)K_{is}(k,m)
    =
    K_{i(t+s)}(n,m), \qquad t,s\in \RR.
    \]
The half-plane ${\C^+}$, however, is the natural domain when
$K_z(n,m)$ is regarded as the kernel associated with the holomorphic
extension of the discrete Laguerre semigroup.

}
\end{remark}

The next lemma was proved in \cite[Lemma 2.3]{Kos1} for $z\in i\RR.$ We present here a direct proof. 

\begin{lemma}\label{lemmmas}
Let $n,m\in\mathbb N_0$ and $z\in\mathbb C$.
\begin{itemize}
\item[(i)] For $\Re z>-1$, 
\[
K_z(n,m)
=
\int_0^\infty e^{-zx}L_n(x)L_m(x)e^{-x}\,dx.
\] 
\item[(ii)] For $\Re \lambda >0 $, $n,m\in \N_0$
$$
\int_0^\infty e^{-\lambda t}K_t(n,m)\,dt=-G_{-\lambda}(n,m).
$$
\end{itemize}

\end{lemma}

\begin{proof}
\noindent (i) Set
\[
I_{n,m}(z)
:=
\int_0^\infty e^{-(1+z)x}L_n(x)L_m(x)\,dx.
\]
We apply the  generating function for the Laguerre polynomials (\ref{eq:Laguerre-generating-function}) to get
\begin{eqnarray*}
\sum_{n,m\geq0} I_{n,m}(z)u^nv^m
&=&
\int_0^\infty e^{-(1+z)x}
\left(\sum_{n\geq0}L_n(x)u^n\right)
\left(\sum_{m\geq0}L_m(x)v^m\right)\,dx\\
&=&
\frac{1}{(1-u)(1-v)}
\int_0^\infty
\exp\left[
-x\left(
1+z+\frac{u}{1-u}+\frac{v}{1-v}
\right)
\right]\,dx\\
&=&
\frac{1}
{(1+z)-z(u+v)+(z-1)uv},
\end{eqnarray*}
 for $|u|,|v|<1$ sufficiently small. 
Put $
a:=\frac{z}{1+z}.
$
Since
\[
(1+z)-z(u+v)+(z-1)uv
=
(1+z)(1-au)(1-av)-\frac{uv}{1+z},
\]
we obtain
\begin{eqnarray*}
\sum_{n,m\geq0} I_{n,m}(z)u^nv^m
&=&
\frac{1}{1+z}
\frac{1}{(1-au)(1-av)}
\frac{1}{
1-\dfrac{uv}
{(1+z)^2(1-au)(1-av)}
}\\
&=&
\frac{1}{1+z}
\sum_{j=0}^\infty
\frac{(uv)^j}{(1+z)^{2j}}
\frac{1}{(1-au)^{j+1}(1-av)^{j+1}}.
\end{eqnarray*}
Using
\[
\frac{1}{(1-au)^{j+1}}
=
\sum_{r=0}^\infty
\binom{r+j}{j}a^r u^r,
\]
and the analogous expansion in the variable $v$, the coefficient of
$u^nv^m$ is
\begin{eqnarray*}
I_{n,m}(z)
&=&
\frac{1}{1+z}
\sum_{j=0}^{\min\{n,m\}}
\frac{1}{(1+z)^{2j}}
\binom{n}{j}\binom{m}{j}
a^{n-j}a^{m-j}\\
&=&
\frac{1}{(1+z)^{n+m+1}}
\sum_{j=0}^{\min\{n,m\}}
\binom{n}{j}\binom{m}{j}
z^{n+m-2j}=K_z(n,m), 
\end{eqnarray*}
as claimed.

\noindent (ii) For $\Re\lambda>0$, we apply the Laplace transform of the kernel
$K_t(n,m)$ in (i) to get
\[
\begin{aligned}
\int_0^\infty e^{-\lambda t}K_t(n,m)\,dt
&=
\int_0^\infty
L_n(x)L_m(x)e^{-x}
\left(
\int_0^\infty e^{-(\lambda+x)t}\,dt
\right)dx\\
&=
\int_0^\infty
\frac{L_n(x)L_m(x)}{\lambda+x}e^{-x}\,dx=-G_{-\lambda}(n,m),\end{aligned}
\]
where we have applied equality (\ref{repres}).
\end{proof}

\begin{theorem}\label{cosemi}
Let $1\le p\le\infty$, and let
\begin{equation}\label{semi}
(W_p(z)a)(n):=\sum_{m=0}^{\infty}K_z(n,m)a(m), \qquad n \in \N_0,\quad a\in \ell^p.
\end{equation}
be the discrete Laguerre semigroup on $\ell^p$. Then

\begin{itemize}
\item [(i)] The map $z\mapsto(W_p(z)a)(n)$ is analytic and absolutely convergent 
 for $n \in \N_0,$ $a\in \ell^p$ and $\Re z>{-1\over 2}$.

\item[(ii)] The family $(W_p(t))_{t\geq0}$ is a contractive $C_0$-semigroup of operators on $c_0$ and $\ell^p$  for $1\le p< \infty $ whose infinitesimal generator is the discrete Laguerre operator $(-H_0, D(H_0))$ and $(-H_p,D(H_p))$ respectively.

\item[(iii)] The family $(W_p(t))_{t\geq0}$ admits
a bounded holomorphic extension on  ${\mathcal B}(\ell^p)$ for $1<p<\infty$ to the sector
\[
\Sigma_{\phi_p}
:=
\left\{
z\in\mathbb C\setminus\{0\}:
|\arg z|<\phi_p
\right\},
\]
where
\[
\phi_p
=
\arccos\left|1-\frac{2}{p}\right|
=
\arcsin\left(\frac{2\sqrt{p-1}}{p}\right).
\]
More precisely, for every $\theta<\phi_p$ there exists a constant
$C_{p,\theta}>0$ such that
\[
\sup_{z\in\Sigma_\theta}
\|W_p(z)\|_{\mathcal B(\ell^p)}
\leq C_{p,\theta}.
\]

\end{itemize}
\end{theorem}

\begin{proof} (i)
If $1<p<\infty$ and $1/p+1/{p'}=1$, H\"older's inequality yields
\[
    \sum_{m=0}^\infty |K_z(n,m)a(m)|
    \leq
    \left(
        \sum_{m=0}^\infty |K_z(n,m)|^{p'}
    \right)^{1/p'}
    \|a\|_p
    <\infty,
\]
where we have applied Proposition \ref{properti} (v). For $p=1$ and $p=\infty$, the corresponding estimates follow directly from Proposition~\ref{properti}(v). 

\noindent (ii) For every $t>0$, the kernel $K_t$ is positive and symmetric, and
satisfies
\[
\sum_{m=0}^{\infty}K_t(n,m)=1,
\qquad
\sum_{n=0}^{\infty}K_t(n,m)=1,
\]
(Proposition \ref{properti} (iv)). Thus $W_p(t)$ is a positive contraction on both $\ell^1$ and $\ell^\infty$. By interpolation,
\[
\|W_p(t)\|_{\mathcal B(\ell^p)}\leq1,
\qquad 1\leq p\leq\infty.
\]
Moreover, symmetry of the kernel implies that $W_2(t)$ is
self-adjoint on $\ell^2$. Hence $(W_p(t))_{t\geq0}$ is a contractive semigroup.

We next prove that $(W_p(t))_{t\geq0}$ is strongly continuous at $t=0$. For every $m\geq0$, we have
\[
    W_p(t)e_m-e_m
    =
    -\int_0^t W_p(s)H_pe_m\,ds.
\]
Indeed, recall that $
    W_p(t)e_m(n)=K_t(n,m),$ and 
by the orthogonality of the Laguerre polynomials,
\begin{eqnarray*}
    \bigl(W_p(t)e_m-e_m\bigr)(n)
    &=&
    K_t(n,m)-\delta_{nm} =
    \int_0^\infty
    \bigl(e^{-tx}-1\bigr)
    L_n(x)L_m(x)e^{-x}\,dx.\\
    &=&
    -\int_0^t
    \int_0^\infty
    xe^{-sx}L_n(x)L_m(x)e^{-x}\,dx\,ds.
\end{eqnarray*}

On the other hand, the three-term recurrence relation
\[
    xL_m(x)
    =
    -mL_{m-1}(x)
    +(2m+1)L_m(x)
    -(m+1)L_{m+1}(x)
\]
and the identity$
    H_pe_m
    =
    -m e_{m-1}
    +(2m+1)e_m
    -(m+1)e_{m+1}$
give
\[
    \bigl(W_p(s)H_pe_m\bigr)(n)
    =
    \int_0^\infty
    xe^{-sx}L_n(x)L_m(x)e^{-x}\,dx.
\]
Consequently,
\[
    \bigl(W_p(t)e_m-e_m\bigr)(n)
    =
    -\int_0^t
    \bigl(W_p(s)H_pe_m\bigr)(n)\,ds,
\]
for every $n\geq0$, and hence
$$
    \|W_p(t)e_m-e_m\|_p \leq
    \int_0^t
    \|W_p(s)H_pe_m\|_p\,ds \leq
    t\|H_pe_m\|_p.
$$
Hence $\lim_{t\to0^+}\|W_p(t)e_m-e_m\|_p=0$
for every $m\geq0$. By linearity, the same conclusion holds for every $a\in c_{00}$ and by density for $a\in c_0$ and $a\in \ell^p$ for $1\le p<\infty.$ 

We next identify the infinitesimal
generator of the $C_0$-semigroup $(W_p(t))_{t\geq0}$ on $\ell^p$ for $1\le p<\infty$.
For $a\in D(H_p)$, one has  $H_pa\in\ell^p$ and  since $(W_p(t))_{t\geq0}$ is strongly
continuous at the origin,
\[
    \lim_{t\to0^+}
    \frac1t\int_0^t W_p(s)H_pa\,ds
    =
    H_pa.
\]
Therefore,
$$
    \lim_{t\to0^+}
    \frac{W_p(t)a-a}{t}
    =
    -H_pa,
    \qquad a\in D(H_p).
$$
For $\lambda \in \C^+$,  the resolvent of
$-H_p$ admits the Laplace representation
\[
    (\lambda I+H_p)^{-1}a(n)
    =
    \int_0^\infty e^{-\lambda t}W_p(t)a(n)\,dt =
    -\sum_{m=0}^\infty
    G_{-\lambda}(n,m)a(m),\quad n\ge 0, \quad a\in \ell^p,
\]
see Theorem \ref{thm:Laguerre-direct-solvability} and Lemma \ref{lemmmas}(ii). The case of $c_0$ can be treated in the same way, following an analogous argument.

\noindent (iii)  The general holomorphy theorem for symmetric contraction semigroups (see, for example, \cite[Theorem 3.13]{Ouha}; see also \cite{Stein,CarbonaroDragicevic} for the general theory of symmetric contraction semigroups and their functional calculus)
therefore implies that, for every $1<p<\infty$, the semigroup admits
a bounded holomorphic extension to
\[
\Sigma_{\phi_p},
\qquad
\phi_p=
\arccos\left|1-\frac{2}{p}\right|.
\]
In particular, for every $0<\theta<\phi_p$,
\[
\sup_{z\in\Sigma_\theta}
\|W_p(z)\|_{\mathcal B(\ell^p)}<\infty.
\]
Uniqueness of
analytic continuation shows that  matrix coefficients of $W_p(z)$ for $z\in\Sigma_\theta$ are given
by the analytic continuation of the real kernel $
K_t(n,m)$ for $t>0$.
\end{proof}

\begin{remark}{\rm 
On \(\ell^\infty\), formula \eqref{semi}
defines a contraction semigroup which is weak-star continuous with
respect to the duality $
    \ell^\infty=(\ell^1)^*.$ Moreover, the operator $H_\infty$ is not densely defined on $\ell^\infty$ (Lemma \ref{lem:domain-H-infty}).
}
\end{remark}

\begin{theorem}\label{extension}
Let $1\leq p\leq\infty$, and let $(W_p(t))_{t>0}$
be the discrete Laguerre semigroup on $\ell^p$.
Then $(W_p(t))_{t>0}$ admits a holomorphic semigroup extension
$(W_p(z))_{\Re z>0}$ to the open right half-plane $
\mathbb C^+.$
More precisely, 
the mapping $
z\mapsto W_p(z)$
is holomorphic from $\mathbb C^+$ into
$\mathcal B(\ell^p)$ and 
for every compact subset $E\subset\mathbb C^+$,
there exists a constant $C_E>0$ such that
\[
\sup_{z\in E}
\|W_p(z)\|_{\mathcal B(\ell^p)}
\leq C_E,
\qquad 1\leq p\leq\infty,
\]
and $
W_p(z+w)=W_p(z)W_p(w),$ for $z,w\in\mathbb C^+.$
\end{theorem}

\begin{proof}
We first establish a uniform estimate for the
absolute column sums of the kernel. Fix a compact set $E\subset\mathbb C^+$.
For $m\geq0$, consider the generating function
\[
F_{z,m}(w)
:=
\sum_{n=0}^\infty K_z(n,m)w^n
=
\frac{\phi_z(w)^m}{1+z-zw},
\]
where
\[
\phi_z(w)
=
\frac{z+(1-z)w}{1+z-zw}.
\]

For $w=e^{i\theta}$, $-\pi\leq\theta\leq\pi$,
a direct calculation gives
\[
|1+z-zw|^2-|z+(1-z)w|^2
=
2\Re z\,|1-w|^2.
\]
Consequently,
\[
|\phi_z(e^{i\theta})|^2
=
1-\frac{2\Re z\,|1-e^{i\theta}|^2}
{|1+z-ze^{i\theta}|^2}|\leq 1.
\]
Therefore, $\phi_z$ is a holomorphic self-map of $\DD$.
Since $E$ is compact in $\mathbb C^+$, there
exists $c_E>0$ such that
\[
|\phi_z(e^{i\theta})|^2 \leq 1-2c_E \theta^2 \leq e^{-2c_E \theta^2}
\]
Therefore,
\[
|\phi_z(e^{i\theta})|^m
\leq e^{-c_E m\theta^2},
\qquad z\in E.
\]

Take $
G_{z,m}(\theta)
=
e^{-im\theta}F_{z,m}(e^{i\theta}).$
Since $\phi_z(1)=1$ and $\phi_z'(1)=1$,
uniform Taylor estimates give
\[
\frac{d}{d\theta}
\left(e^{-i\theta}
\phi_z(e^{i\theta})\right)
=O_E(|\theta|).
\]
It follows that, for $m\geq2$,
\[
|G_{z,m}(\theta)|
\leq C_E e^{-c_E m\theta^2}
\]
and
\[
|G'_{z,m}(\theta)|
\leq C_E(1+m|\theta|)
e^{-c_E(m-1)\theta^2}.
\]

By Parseval's identity for Fourier series, we have
\begin{eqnarray*}
\sum_{n=0}^\infty |K_z(n,m)|^2
&=&
\frac{1}{2\pi}\int_{-\pi}^{\pi}
\left|F_{z,m}(e^{i\theta})\right|^2\,d\theta
\leq
\frac{C_E^2}{2\pi}
\int_{-\pi}^{\pi}e^{-2c_E m\theta^2}\,d\theta\le 
\frac{C_E^2}{2\pi}
\sqrt{\frac{\pi}{2c_E m}}.
\end{eqnarray*}
Consequently, there exists a constant $C_E'>0$,
independent of $m$ and $z\in E$, such that
\[
\sum_{n=0}^\infty |K_z(n,m)|^2
\leq C_E' m^{-1/2},
\qquad m\geq1,\quad z\in E.
\]
Similarly, we apply again Parseval's identity to get
\[
\sum_{n=0}^\infty
(n-m)^2|K_z(n,m)|^2=
\frac{1}{2\pi}
\int_{-\pi}^{\pi}|G_{z,m}'(\theta)|^2\,d\theta \leq
C_E\int_{-\pi}^{\pi}
(1+m|\theta|)^2
e^{-2c_E(m-1)\theta^2}\,d\theta
\leq C_E m^{1/2}.
\]

By the Cauchy--Schwarz inequality,
$$
\sum_{n=0}^\infty|K_z(n,m)|
\leq
\left(
\sum_{n=0}^\infty
\frac{1}{1+(n-m)^2/m}
\right)^{1/2}
\left(
\sum_{n=0}^\infty
\left(1+\frac{(n-m)^2}{m}\right)
|K_z(n,m)|^2
\right)^{1/2}.
$$
The first factor is bounded by $C m^{1/4}$,
whereas the second is bounded by
$C_E m^{-1/4}$. Hence
\[
\sup_{z\in E}\sup_{m\geq2}
\sum_{n=0}^\infty|K_z(n,m)|<\infty.
\]
The cases $m=0,1$ follow directly from the
generating function. Therefore,
\[
\sup_{z\in E}\sup_{m\geq0}
\sum_{n=0}^\infty|K_z(n,m)|
\leq C_E.
\]

Since $K_z(n,m)=K_z(m,n)$, the same estimate
holds for the absolute row sums. The Schur
test consequently gives
\[
\sup_{z\in E}
\|W_p(z)\|_{\mathcal B(\ell^p)}
\leq C_E,
\qquad 1\leq p\leq\infty.
\]

We next prove holomorphy. For every fixed
$n,m\geq0$, the function $z\mapsto K_z(n,m)$
is holomorphic on $\mathbb C^+$. For $1\leq p<\infty$, finite sequences are
dense in $\ell^p$. The kernel formula and the
local operator bounds imply that
$z\mapsto W_p(z)a$ is holomorphic for every
$a\in\ell^p$.

For $p=\infty$, we use duality and the
symmetry of the kernel. Indeed, $
W_\infty(z)=W_1(z)^*,$
and the transpose map is
bounded and complex-linear, the operator
family $z\mapsto W_\infty(z)$ is holomorphic
in operator norm.

Finally, the semigroup identity $
W_p(z+w)=W_p(z)W_p(w)
$
follows from the corresponding identity for
positive real parameters and the identity
theorem for holomorphic operator-valued
functions, applied successively in $z$
and $w$.
\end{proof}

The next proposition gives a complex-time estimate beyond the sector of bounded holomorphy. 
\begin{proposition}\label{shift}
Let $1\leq p\leq\infty$ and let
    $W_p(z)$
be the discrete Laguerre semigroup defined in (\ref{semi}). Then, for every $z\in\mathbb C$
with $\Re z>0$,
\[
    \|W_p(z+1)\|_{\mathcal B(\ell^p)}
    \leq
    \left(\frac{|z|}{\Re z}\right)^{
        2\left|\frac1p-\frac12\right|
    }.
\]
\end{proposition}

\begin{proof}
Consider the Poisson transformation
\[
    \mathcal P f(n)
    :=
    \int_0^\infty
    f(s)e^{-s}\frac{s^n}{n!}\,ds,
    \qquad n\geq0, 
\]
studied in \cite{Mi}. Then 
the operator $\mathcal P$ is a contraction from
$L^p(\mathbb R_+)$ into $\ell^p$ for every $1\leq p\leq\infty$.
Its transpose
\[
    \mathcal P^*a(s)
    =
    e^{-s}\sum_{n=0}^\infty a(n)\frac{s^n}{n!}
\]
is likewise a contraction from $\ell^p$ into $L^p(\mathbb R_+)$. Let
\[
    \mathcal Lf(s)
    :=
    -\frac{d}{ds}\left(s\frac{df}{ds}\right)
    =
    -sf''(s)-f'(s).
\]
A direct computation gives the intertwining relation
$
    H_p\mathcal P=\mathcal P\mathcal L
$
on a suitable core. Consequently,$
    W_p(z)\mathcal P
    =
    \mathcal P e^{-z\mathcal L},$ for  $\Re z>0.$ On the other hand, $
    \mathcal P\mathcal P^*=W_p(1)$, see \cite[Theorem 2.2 (v)]{Mi}.

Combining these identities and using the semigroup property, we obtain
$$
    W_p(z+1)
    =
    W_p(z)W_p(1)=
    W_p(z)\mathcal P\mathcal P^*=
    \mathcal P e^{-z\mathcal L}\mathcal P^*.
$$
Therefore,
\[
    \|W_p(z+1)\|_{\mathcal B(\ell^p)}
    \leq
    \|e^{-z\mathcal L}\|_{\mathcal B(L^p)}.
\]
It remains to estimate the continuous semigroup. Under the change of
variables $
    s=\frac{r^2}{4},
$
the operator $\mathcal L$ becomes the radial Laplacian in
$\mathbb R^2$:
\[
    \mathcal L f\left(\frac{r^2}{4}\right)
    =
    -\left(
        \frac{d^2}{dr^2}
        +\frac1r\frac{d}{dr}
      \right)
      f\left(\frac{r^2}{4}\right).
\]
Thus $e^{-z\mathcal L}$ is the restriction of the complex heat
semigroup on $\mathbb R^2$ to radial functions. The complex Gaussian kernel on $\mathbb R^2$ is
\[
    G_z(x)
    =
    \frac1{4\pi z}
    \exp\left(-\frac{|x|^2}{4z}\right),
    \qquad \Re z>0.
\]
Hence
$$
    \|G_z\|_{L^1(\mathbb R^2)}=
    \frac1{4\pi|z|}
    \int_{\mathbb R^2}
    \exp\left(
       -\frac{\Re z}{4|z|^2}|x|^2
    \right)\,dx\\
    = \frac{|z|}{\Re z}.
$$
Young's inequality therefore yields
\[
    \|e^{-z\mathcal L}\|_{{\mathcal B(L^1)}},
    \;
    \|e^{-z\mathcal L}\|_{{\mathcal B(L^\infty)}}
    \leq
    \frac{|z|}{\Re z}.
\]
Moreover, since $\mathcal L$ is non-negative and self-adjoint on
$L^2(\mathbb R_+)$,
$
    \|e^{-z\mathcal L}\|_{{\mathcal B(L^2)}}\leq1.
$ Interpolating between $p=1$ and $p=2$, and between $p=2$ and
$p=\infty$, gives
\[
    \|e^{-z\mathcal L}\|_{{\mathcal B(L^p)}}
    \leq
    \left(\frac{|z|}{\Re z}\right)^{
        2\left|\frac1p-\frac12\right|
    }.
\]
Consequently,
\[
    \|W_p(z+1)\|_{\mathcal B(\ell^p)}
    \leq
    \left(\frac{|z|}{\Re z}\right)^{
        2\left|\frac1p-\frac12\right|
    },
\]
for every $1\leq p\leq\infty$ and $\Re z>0$.
\end{proof}

 The Hilbert space case is particularly simple. Indeed, the discrete
Laguerre operator $H_2$ is a non-negative self-adjoint operator on
$\ell^2$. More precisely, the Laguerre transform
\[
    \mathcal F:\ell^2\longrightarrow L^2(\mathbb R_+,e^{-x}\,dx),
    \qquad
    \mathcal F(a)(x)
    :=
    \sum_{n=0}^\infty a(n)L_n(x),
\]
is unitary and diagonalizes $H_2$, $
    \mathcal F H_2\mathcal F^{-1}=M_x,$
where $M_x$ denotes the multiplication operator by $x$. Consequently,
for every $z\in\mathbb C$ with $\Re z\geq0$, $
    \mathcal F W_2(z)\mathcal F^{-1}
    =
    M_{e^{-zx}}.$
It follows that
\[
    \|W_2(z)\|_{{\mathcal B(\ell^2)}}
    =
    \sup_{x\geq0}|e^{-zx}|
    =1,
    \qquad \Re z\geq0.
\]
Hence $(W_2(it))_{t\in\R}$ is a unitary $C_0$-group, since the corresponding multiplier has modulus one; see \cite[Theorem 2.1]{Kos1} for further details. 

Under the usual identification $F:\ell^2\to H^2(\DD)$, given by, 
\[
F_a(z):=\sum_{n=0}^{\infty}a(n)z^n, \qquad a\in \ell^2, \qquad z\in \DD.
\]
We get
\begin{equation}\label{hardy}
F_{W_p(t)a}(z)
=
\frac{1}{1+t(1-z)}
F_a\left(
\frac{z+t(1-z)}
     {1+t(1-z)}
\right).
\end{equation}
Note that the linear fractional maps
\[
\varphi_s(z)
:=
\frac{z+s(1-z)}{1+s(1-z)},
\qquad s\geq0,
\]
form a parabolic semigroup of holomorphic self-maps of the unit
disk with Denjoy--Wolff point $1$; see \cite{Si} for further details. The generating-function representation above is naturally related to weighted composition operators on spaces of analytic functions; for the general theory of composition operators, see \cite{CowenMacCluer}.

\begin{remark}{\rm In view of the previous results, it seems natural to conjecture that
the discrete Laguerre semigroup satisfies the estimate
\[
    \|W_p(z)\|_{\mathcal B(\ell^p)}
    \leq
    \left(\frac{|z|}{\Re z}\right)^{
        2\left|\frac1p-\frac12\right|},
    \qquad \Re z>0,
\]
for every $1\leq p\leq\infty$. Notice that this estimate is exact in the Hilbert space case $p=2$.
Moreover, the corresponding shifted estimate in Proposition \ref{shift}
holds for every $1\leq p\leq\infty$, providing further evidence for
the conjectured bound.

In fact, since the kernel is symmetric and by interpolation with the $\ell^2$ estimate, it would be
enough to establish the endpoint estimate
\[
    \sup_{n\geq0}
    \sum_{m=0}^\infty |K_z(n,m)|
    \leq
    \frac{|z|}{\Re z},
    \qquad \Re z>0.
\]
}
\end{remark}

Finally, we describe the fine spectra of $(W_p(t))_{t>0}$ on $c_0$ and $\ell^p$ for $1\le p\le \infty.$

\begin{theorem}\label{thm:spectrum-Wp} Let $1\le p\le\infty$ and let $(W_p(t))_{t>0}$ be the discrete Laguerre semigroup defined by (\ref{semi}). Then $\sigma(W_p(t))=[0, 1]$ for $1\le p\le\infty$ and $t>0.$ In particular the following spectral decomposition holds for $t>0$.
\begin{itemize}
\item[(i)]$\sigma_{p}(W_p(t))=\emptyset$ for $1\le p\le 4$; $\sigma_{p}(W_p(t))=(0,1)$ for $4<p<\infty$ and $\sigma_{p}(W_\infty(t))=(0,1]$.
\item[(ii)]$\sigma_{ap}(W_p(t))=[0, 1]$ for $1\le p\le\infty.$
\item[(iii)]$\sigma_{r}(W_1(t))= (0,1]$;  $\sigma_{r}(W_p(t))= (0,1)$ for $1<p<{4\over 3}$ and $\sigma_{r}(W_p(t))=\emptyset$ for ${4\over 3}\le p\le \infty.$
\item[(iv)]$\sigma_{ess}(W_p(t))= [0, 1]$ for $1\le p\le\infty.$
\end{itemize}
\end{theorem} 
    
\begin{proof} For $1\leq p<\infty,$ $(W_p(t))_{t>0}$ is an analytic semigroup (Theorem \ref{extension}) and the spectral mapping theorem holds (\cite[Corollary IV.3.12]{En-Na-00}), 
$$
(0,1]=e^{-t\sigma (H_p)}=\sigma(W_p(t))\backslash \{0\}, \qquad t>0.
$$
As $\sigma(W_p(t))$ is a closed set, we conclude $[0,1]= \sigma(W_p(t))$ for $t>0.$ Finally as $W_\infty(t)=(W_1(t))^* $, we obtain $\sigma(W_\infty(t))= \sigma(W_1(t))=[0,1]$ for $t>0.$

\noindent (i) We apply \cite[Corollary IV.3.7]{En-Na-00} and Theorem  \ref{spectrum} (i) to obtain $\sigma_{p}(W_p(t))\backslash \{0\}=\emptyset$ for $1\le p\le 4$; $\sigma_{p}(W_p(t))\backslash \{0\}=(0,1)$ for $4<p<\infty$ and $\sigma_{p}(W_\infty(t))\backslash \{0\}=(0,1]$. For $p=\infty$, we apply \cite[Corollary IV.3.7]{En-Na-00} to the restriction of the semigroup to its closed subspace of strong continuity. Note that $0\not \in \sigma_{p}(W_p(t))$ for $1\le p\le \infty$. Indeed, in the case that $W_p(t)x=0$ for some $t>0$ and $x\in \ell^p,$ we conclude that $(W_p(z)x)(n)=0$ for all $n\ge 0$ and $\Re z>0$ (Theorem \ref{extension}); taking the coordinatewise limit as $z\downarrow0$ gives $x=0$.

\noindent (ii)  We apply \cite[Corollary IV.3.6]{En-Na-00} and Theorem  \ref{spectrum} (ii) to obtain 
$(0, 1] \subset \sigma_{ap}(W_p(t))$ for $t>0 $ and $1\le p\le\infty.$
Since $\sigma_{ap}(W_p(t))$ is closed, we obtain $[0,1]=\sigma_{ap}(W_p(t)).$

\noindent (iii) We apply \cite[Proposition IV.1.12]{En-Na-00} to get $\sigma_{r}(W_1(t))= (0,1]$;  $\sigma_{r}(W_p(t))= (0,1)$ for $1<p<{4\over 3}$ and $\sigma_{r}(W_p(t))=\emptyset$ for ${4\over 3}\le p\le \infty.$

\noindent (iv) Since every point of $[0,1]$ is a non-isolated boundary point of the spectrum and hence belongs to the Fredholm essential spectrum, $\sigma_{ess}(W_p(t))= [0,1]$ for $1\le p\le \infty$ and $t>0$.
\end{proof}

The proof of the following theorem is similar to that of the preceding one and is left to the reader.

\begin{theorem}

Let $(W_0(t))_{t>0}$ be the discrete Laguerre semigroup defined by (\ref{semi})  on $c_0$. Then 
    $\sigma(W_0(t))=[0,1]$ for $t>0$. In particular,
\begin{itemize}
\item[(i)]$\sigma_{p}(W_0(t))=(0,1)$.
\item[(ii)]$\sigma_{ap}(W_0(t))=[0, 1]$.
\item[(iii)]$\sigma_{r}(W_0(t))= \emptyset$.
\item[(iv)]$\sigma_{ess}(W_0(t))= [0, 1]$.
\end{itemize}

\end{theorem}

\section{Factorization of heat semigroup $(W_p(t))_{t>0}$ }
\setcounter{theorem}{0}
\setcounter{equation}{0}

In this section, we relate the discrete Laguerre semigroup $(W_p(t))_{t>0}$ to two binomial semigroups $(T_p(t))_{t>0}$ and $(S_p(t))_{t>0}$ defined in (\ref{semis}) acting on \(\ell^p\) for \(1\leq p\leq\infty\). The families \((T_p(t))_{t\geq0}\) and
\((S_p(t))_{t\geq0}\) are positive contraction semigroups, strongly continuous for $1\le p<\infty$ and weak-$*$ continuous for $p=\infty$. Moreover, 
\begin{equation*}
    T_p(t)^*=S_{p'}(t),
    \qquad
    S_p(t)^*=T_{p'}(t), \qquad 1\le p < \infty.
\end{equation*}
The infinitesimal generator (in the weak-$*$ sense for $p=\infty$) of \((T_p(t))_{t\geq0}\) is the maximal
realization of
\begin{equation*}
    (A_pa)(n)
    :=
    na(n-1)-\left(n+\frac1p\right)a(n),
    \qquad n\geq0,
\end{equation*}
where \(a(-1):=0\). The infinitesimal generator (in the weak-$*$ sense for $p=\infty$) of \((S_p(t))_{t\geq0}\) is the maximal
realization of
\begin{equation*}
    (B_pa)(n)
    :=
    (n+1)a(n+1)
    -\left(n+1-\frac1p\right)a(n),
    \qquad n\geq0,
\end{equation*}
see more details in \cite[Section 6.1]{AM2018}. 

A direct calculation on sequences $(a(n))_{n\ge 0}\subset \C$ gives the following identities where the operator $H$ is defined in (\ref{eq:discrete-Laguerre-operator}).

\begin{proposition} For $1\le p\le \infty$, the following equalities hold on $c_{00}$.
\begin{itemize}
    \item[(i)] $A_p+B_p=-H$.
     \item[(ii)] $[A_p,B_p]
    :=
    A_pB_p-B_pA_p
    =
    -H.$
\end{itemize}
    
\end{proposition}

Since \(A_p\) and \(B_p\) do not commute, the product \(T_p(t)S_p(t)\) is not obtained by applying
the usual exponential formula for commuting generators.

\begin{theorem}
\label{thm:TS-Laguerre-factorization}
Let \(1\leq p\leq\infty\) and \(t\geq0\). Then

\begin{itemize}
    \item[(i)]  $T_p(t)S_p(t)=W_p(e^{t}-1)$ and  equivalently, 
    $$W_p(s)
    =
    T_p\bigl(\log(1+s)\bigr)
    S_p\bigl(\log(1+s)\bigr), \qquad s\geq0.
$$
     \item[(ii)]  $S_p(t)T_p(t)=
    W_p(1-e^{-t})$ and
    $$
   W_p(s)
    =
    S_p\bigl(-\log(1-s)\bigr)
    T_p\bigl(-\log(1-s)\bigr), \qquad 0\leq s<1.
    $$

 \item[(iii)] $ S_p(t)T_p(t)
    =
    T_p(\log(2-e^{-t}))S_p(\log(2-e^{-t})).
    $
\end{itemize}

\end{theorem}

\begin{proof} (i) We write $r=e^{-t}$ and consider the 
the matrix coefficients of \(T_p(t)\) and \(S_p(t)\) are
\begin{eqnarray*}
    T_{p,t}(n,j)
    &=&
    e^{-t/p}
    \binom{n}{j}r^j(1-r)^{n-j},
    \qquad 0\leq j\leq n,
    \\
    S_{p,t}(j,m)
    &=&
    e^{-t(1-1/p)}
    r^j
    \binom{m}{j}(1-r)^{m-j},
    \qquad j\leq m.
\end{eqnarray*}
Consequently, the kernel of \(T_p(t)S_p(t)\) is
$$
    P_t(n,m):=
    \sum_{j=0}^{\min\{n,m\}}
    T_{p,t}(n,j)S_{p,t}(j,m)=
    r
    \sum_{j=0}^{\min\{n,m\}}
    \binom{n}{j}\binom{m}{j}
    r^{2j}(1-r)^{n+m-2j}.
$$
Now we consider Definition \ref{kernelK} to show 
$$
    K_{e^t-1}(n,m)=
    r
    \sum_{j=0}^{\min\{n,m\}}
    \binom{n}{j}\binom{m}{j}
    r^{2j}(1-r)^{n+m-2j}= P_t(n,m),
$$
and we obtain the equality. The proof of item (ii) is analogous. Finally, item (iii) follows immediately from (i) and (ii).

\end{proof}

\begin{remark}{\rm  Note that
\begin{eqnarray*}
    \frac{d}{dt}\bigl(T_p(t)S_p(t)\bigr)
    &=&
    -e^tH_p W_p(e^t-1),\\
    \frac{d}{dt}\bigl(S_p(t)T_p(t)\bigr)
    &=&
    -e^{-t}H_p
    W_p(1-e^{-t}).
\end{eqnarray*}
Thus, the two products solve non-autonomous evolution equations whose
time-dependent generators are respectively $
    -e^tH_p$ {and} $
    -e^{-t}H_p$ and coincide at $t=0$.

}
    
\end{remark}

\begin{theorem}\label{factor}
Let $1\leq p\leq\infty$ and $t>0$, and let
 $(W_p(s))_{s\geq0}$ denote the discrete Laguerre semigroup
generated by $-H_p$. Then,

\begin{itemize}
    \item[(i)] for every $
0<\varepsilon<\frac{1-e^{-t}}{2},$
there exists a bounded operator $
R_{\varepsilon,p}\in\mathcal B(\ell^p)$
such that $
T_p(t)=R_{\varepsilon,p}W_p(\varepsilon).$

\item[(ii)] for every $
0<\varepsilon<\frac{e^t-1}{2},$
there exists a bounded operator $
Q_{\varepsilon,p}\in\mathcal B(\ell^p)$
such that $
S_p(t)=Q_{\varepsilon,p}W_p(\varepsilon).$

\end{itemize}
\end{theorem}

\begin{proof} (i)
Take $
0<\varepsilon<\frac{1-e^{-t}}{2}$ and consider the analytic maps
\begin{eqnarray*}
D(z)
&:=&
1-\varepsilon-\bigl(1-e^{-t}-\varepsilon\bigr)z,\\
\phi(z)
&:=&
\frac{(e^{-t}+\varepsilon)z-\varepsilon}
     {1-\varepsilon-\bigl(1-e^{-t}-\varepsilon\bigr)z}, \qquad z\in \DD.
\end{eqnarray*}
For $z\in \DD$, $\vert D(z)\vert\ge e^{-t}$, and $\phi$ is a holomorphic self-map of the unit disk.
Indeed, for $z=e^{i\theta}$,
\[
 |D(e^{i\theta})|^2
 -
 \left|(e^{-t}+\varepsilon)e^{i\theta}-\varepsilon\right|^2
 =
 2(1-e^{-t}-2\varepsilon)(1-\cos\theta).
\]
Since $
0<\varepsilon<\frac{1-e^{-t}}{2},
$
it follows that
$
|\phi(e^{i\theta})|<1,$
for $ 0<|\theta|\leq\pi,$
whereas $\phi(1)=1$. Moreover, $D$ has no zeros in
$\overline{\mathbb D}$. Hence, by the maximum modulus principle, $
\phi(\mathbb D)\subset\mathbb D,$ and, more precisely,
$
\phi(\overline{\mathbb D})\cap\mathbb T=\{1\}.
$
For fixed $m\ge0$, consider the analytic function $e^{-t/p}\frac{\phi(z)^m}{D(z)}$ expressed as a power series
$$
\sum_{n=0}^{\infty}R_{\varepsilon,p}(n,m)z^n
=
e^{-t/p}\frac{\phi(z)^m}{D(z)}, \qquad z\in \DD.
$$
Thus, by Cauchy's formula,
\[
R_{\varepsilon,p}(n,m)
=
\frac{e^{-t/p}}{2\pi}
\int_{-\pi}^{\pi}
\frac{\phi(e^{i\theta})^m}
     {D(e^{i\theta})}
e^{-in\theta}\,d\theta.
\]
In order to estimate these coefficients, consider
$
h(u):=\log\phi(e^u),
$
for real $u$ sufficiently close to zero. Since $\phi(1)=1$,
a direct computation gives $
h(0)=0,$ $
h'(0)=e^t,
$
and
$
h''(0)
=
e^{2t}\bigl(1-e^{-t}-2\varepsilon\bigr)>0.$
Consequently,
\[
h(u)
=
e^tu
+
\frac{e^{2t}(1-e^{-t}-2\varepsilon)}{2}u^2
+
O(u^3),
\qquad u\to0,
\]
or, equivalently,
\[
\log\phi(e^{i\theta})
=
ie^t\theta
-
\frac{e^{2t}(1-e^{-t}-2\varepsilon)}{2}
\theta^2
+
O(|\theta|^3),
\qquad \theta\to0.
\]

Since $h''(0)>0$, the Taylor expansion of $h(u+i\theta)$ yields, uniformly for sufficiently small $|u|$ and $|\theta|$,
\[
|\phi(e^{u+i\theta})|\leq \phi(e^u)e^{-c\theta^2}.
\]
Moreover, by the strict inequality $|\phi(e^{i\theta})|<1$ for $0<|\theta|\leq\pi$, continuity and compactness allow us to extend this estimate to the whole interval $[-\pi,\pi]$, provided that $|u|$ is sufficiently small. Since $D$ has no zeros on a neighborhood of the closed unit disk, Cauchy's formula on the circle $|z|=e^u$ gives
\[
|R_{\varepsilon,p}(n,m)|
\leq \frac{Ce^{-t/p}}{\sqrt{m+1}}e^{mh(u)-nu}.
\]
This estimate holds uniformly for sufficiently small $|u|$ and all $n,m\geq0$. Consequently,
a standard saddle-point argument
(see, for instance, \cite[Chapter 5]{Bruijn} and \cite[Chapter VIII]{FlajoletSedgewick})
yields constants $C,c>0$, depending only on $t$ and $\varepsilon$, such that
\begin{equation}\label{esti}
|R_{\varepsilon,p}(n,m)|
\leq
\frac{C e^{-t/p}}{\sqrt{m+1}}
\exp\left[
-c\min\left\{
\frac{(n-e^tm)^2}{m+1},
\,|n-e^tm|
\right\}
\right]
\end{equation}
for all $n,m\geq0$. For $m=0$, a fixed positive $u$ in the preceding estimate gives the required exponential decay. For $m\geq1$, we can consider a central region
$
|n-e^tm|\leq\delta(m+1),
$ for some $\delta > 0.$
One deforms the Cauchy contour to $|z|=e^{u_0}$, where $u_0$ is
chosen so that
$
h'(u_0)=\frac{n}{m}
$, which is the saddle point of the exponent.
The preceding uniform estimate gives
\[
|R_{\varepsilon,p}(n,m)|
\leq
\frac{C e^{-t/p}}{\sqrt{m+1}}
e^{mh(u_0)-nu_0},
\]
for some $C>0$. Since $h''(0)>0$, we can take small enough values of $u$ where $h''(u)>0$, and strong convexity of $h$ applied to the points $u=0$ and $u=u_0$ combined with the Mean Value Theorem gives that there exists $ c>0$ such that

\[
mh(u_0)-nu_0
\leq
-c\frac{(n-e^tm)^2}{m+1},
\]
proving the bound in the central region.

Outside the central region, we do not need the saddle point argument. A fixed
deformation of the contour to $|z|=e^v$ for the case $n-e^tm\geq \delta(m+1)$ and $|z|=e^{-v}$ for the case $-(n-e^tm)\geq \delta(m+1)$, fixing $v>0$ small enough and using Taylor's expansion near $u=0$ yields
\[
|R_{\varepsilon,p}(n,m)|
\leq
\frac{C e^{-t/p}}{\sqrt{m+1}}
e^{-c|n-e^tm|}.
\]
Combining both estimates gives (\ref{esti}). We now prove the following two Schur estimates,
$$
\sup_{m\geq0}
\sum_{n=0}^{\infty}|R_{\varepsilon,p}(n,m)|
\leq M_1<\infty, \qquad \sup_{n\geq0}
\sum_{m=0}^{\infty}|R_{\varepsilon,p}(n,m)|
\leq M_\infty<\infty.
$$
First, fix $m\geq0$. In the central region, the inequality (\ref{esti}) gives
\[
|R_{\varepsilon,p}(n,m)|
\leq
\frac{C e^{-t/p}}{\sqrt{m+1}}
\exp\left(
-c\frac{(n-e^tm)^2}{m+1}
\right).
\]
Therefore,
$$
\sum_{n\geq0}^{\mathrm{central}}
|R_{\varepsilon,p}(n,m)|
\leq
\frac{C e^{-t/p}}{\sqrt{m+1}}
\sum_{n\in\mathbb Z}
\exp\left(
-c\frac{(n-e^tm)^2}{m+1}
\right)\leq C_1 e^{-t/p},
$$
where we have used the elementary uniform estimate
\[
\sum_{n\in\mathbb Z}
\exp\left(-c\frac{(n-x)^2}{M}\right)
\leq C\sqrt{M},
\qquad x\in\mathbb R,\quad M\geq1.
\]
The complementary region is controlled by the exponential
part of (\ref{esti}) and is therefore uniformly summable. Hence there exists $ M_1>0$ such that
$$
\sup_{m\geq0}
\sum_{n=0}^{\infty}|R_{\varepsilon,p}(n,m)|
\leq M_1<\infty.
$$

We next estimate the row sums. In the central region $
|n-e^tm|\leq\delta(m+1),$
we have $
m+1\asymp n+1.$
Furthermore,
$
n-e^tm=-e^t(m-e^{-t}n),
$
and hence
\[
\frac{(n-e^tm)^2}{m+1}
\asymp
\frac{(m-e^{-t}n)^2}{n+1}.
\]
It follows from (\ref{esti}) that
\[
|R_{\varepsilon,p}(n,m)|
\leq
\frac{C e^{-t/p}}{\sqrt{n+1}}
\exp\left(
-c\frac{(m-e^{-t}n)^2}{n+1}
\right),
\]
in the central region. Consequently,
$$
\sum_{m\geq0}^{\mathrm{central}}
|R_{\varepsilon,p}(n,m)|\leq
\frac{C e^{-t/p}}{\sqrt{n+1}}
\sum_{m\in\mathbb Z}
\exp\left(
-c\frac{(m-e^{-t}n)^2}{n+1}
\right)                               \leq C_2 e^{-t/p}.
$$
Outside the central region, the exponential estimate in (\ref{esti})
again gives a uniformly summable tail. Thus there exists $ M_\infty >0$ such that
$$
\sum_{m=0}^{\infty}|R_{\varepsilon,p}(n,m)|
\leq M_\infty<\infty.
$$

Now we define the operator $R_{\varepsilon,p}a(n):=\sum_{m=0}^{\infty} R_{\varepsilon,p}(n,m)a(m)$. The two estimates above immediately imply boundedness on the
endpoint spaces. Indeed, $\|R_{\varepsilon,p}a\|_1
\leq
M_1\|a\|_1,$ for   $a\in\ell^1,$
and
$
\|R_{\varepsilon,p}a\|_\infty
\leq
M_\infty\|a\|_\infty,$ for  $a\in\ell^\infty.$
Finally, by the Schur test, or equivalently by the
Riesz--Thorin interpolation theorem,
\[
\|R_{\varepsilon,p}\|_{\ell^p\to\ell^p}
\leq
M_1^{1/p}M_\infty^{1-1/p},
\qquad 1\leq p\leq\infty.
\]
Therefore, $
R_{\varepsilon,p}\in\mathcal B(\ell^p),$
for  $1\leq p\leq\infty,$
as claimed.

Now we show $T_p(t)=R_{\varepsilon,p}W_p(\varepsilon).$ For a sequence $a=(a(n))_{n\geq0}$, write
\[
F_a(z):=\sum_{n=0}^{\infty}a(n)z^n.
\]
From the definition of $R_{\varepsilon,p}$ we obtain
\[
F_{R_{\varepsilon,p}a}(z)
=
\frac{e^{-t/p}}{D(z)}F_a(\phi(z)).
\]
On the other hand,  we use the generating function representation of the
discrete Laguerre semigroup given in (\ref{hardy}) to get
$$
F_{R_{\varepsilon,p}W_p(\varepsilon)a}(z)
=
\frac{e^{-t/p}}{D(z)}
\frac{1}{1+\varepsilon(1-\phi(z))}\,
F_a\left(
\frac{\phi(z)+\varepsilon(1-\phi(z))}
     {1+\varepsilon(1-\phi(z))}
\right).
$$
Now, a direct computation gives
\begin{eqnarray*}
\frac{1}{D(z)}
\frac{1}{1+\varepsilon(1-\phi(z))}
&=&
\frac{1}{1-(1-e^{-t})z},\\
\frac{\phi(z)+\varepsilon(1-\phi(z))}
     {1+\varepsilon(1-\phi(z))}
&=&
\frac{e^{-t}z}
     {1-(1-e^{-t})z}.
\end{eqnarray*}
It follows that
\[
F_{R_{\varepsilon,p}W_p(\varepsilon)a}(z)
=
\frac{e^{-t/p}}
     {1-(1-e^{-t})z}
F_a\left(
\frac{e^{-t}z}
     {1-(1-e^{-t})z}
\right)=F_{T_p(t)a}(z),
\]
see \cite[Theorem 4.1]{AM2018}. Hence,
by uniqueness of Taylor coefficients,
we conclude that
$
T_p(t)=R_{\varepsilon,p}W_p(\varepsilon).
$

The proof of item (ii) is similar to (i). We sketch the main points of the proof. For $
0<\varepsilon<\frac{e^t-1}{2}$, 
we define the matrix $
\bigl(Q_{\varepsilon,p}(n,m)\bigr)_{n,m\geq0}$
by
\[
\sum_{n=0}^{\infty}Q_{\varepsilon,p}(n,m)z^n
=
e^{-t(1-1/p)}
\frac{\psi(z)^m}{E(z)},
\qquad z\in\mathbb D,
\]
where
$$
E(z)
:=
1-\varepsilon e^{-t}(1-z),\qquad
\psi(z)
:=
\frac{
1-(1+\varepsilon)e^{-t}
 +(1+\varepsilon)e^{-t}z
}{
1-\varepsilon e^{-t}
 +\varepsilon e^{-t}z
}.
$$
Moreover, if $z=e^{i\theta}$, then a direct computation gives
$$
|E(e^{i\theta})|^2
-
\left|
1-(1+\varepsilon)e^{-t}
 +(1+\varepsilon)e^{-t}e^{i\theta}
\right|^2=
2e^{-2t}
\bigl(e^t-1-2\varepsilon\bigr)
(1-\cos\theta).
$$
and $
|\psi(e^{i\theta})|<1,$ for  $0<|\theta|\leq\pi,$
whereas $\psi(1)=1$. Furthermore, for $|z|\leq1$,
$$
|E(z)|=
|1-\varepsilon e^{-t}+\varepsilon e^{-t}z|
\geq
1-\varepsilon e^{-t}-\varepsilon e^{-t}|z|
\geq
1-2\varepsilon e^{-t}>0.
$$
Thus $E$ has no zeros in $\overline{\mathbb D}$, and $\psi$ is a
holomorphic self-map of $\mathbb D$.

Using arguments similar to those in item (i), there exist constants $C,c>0$, depending only on
$t$ and $\varepsilon$, such that
\[
|Q_{\varepsilon,p}(n,m)|
\leq
\frac{Ce^{-t(1-1/p)}}{\sqrt{m+1}}
\exp\left[
-c\min\left\{
\frac{(n-e^{-t}m)^2}{m+1},
\,|n-e^{-t}m|
\right\}
\right]
\]
for every $n,m\geq0$. In particular,
$$
\sup_{m\geq0}
\sum_{n=0}^{\infty}|Q_{\varepsilon,p}(n,m)|<\infty, \qquad
\sup_{n\geq0}
\sum_{m=0}^{\infty}|Q_{\varepsilon,p}(n,m)|<\infty.
$$
Define $Q_{\varepsilon,p}a(n):=\sum_{m=0}^{\infty} Q_{\varepsilon,p}(n,m)a(m).$ As a consequence of the estimates above,
$
Q_{\varepsilon,p}\in\mathcal B(\ell^p),$ for $1\leq p\leq\infty$ and 
$
S_p(t)=Q_{\varepsilon,p}W_p(\varepsilon), 
$
due to
\begin{eqnarray*}
F_{Q_{\varepsilon,p}W_p(\varepsilon)a}(z)
&=&
\frac{e^{-t(1-1/p)}}{E(z)}
\frac{1}{1+\varepsilon(1-\psi(z))}
F_a\left(
\frac{\psi(z)+\varepsilon(1-\psi(z))}
     {1+\varepsilon(1-\psi(z))}
\right)\\
&=&e^{-t(1-1/p)}
F_a(1-e^{-t}+e^{-t}z)=F_{S_p(t)a}(z)
\end{eqnarray*}
see \cite[Theorem 4.1]{AM2018} and uniqueness of Taylor coefficients.
\end{proof}

\subsection*{Use of AI tools}
 The authors used OpenAI Codex in the review of the literature, in the preparation of the manuscript, including language editing and typesetting, and in the final verification of the correctness of some arguments. This tool was also used in drafting and revising some of the proofs, in particular in Theorem 3.7 and Theorem 4.4. All arguments have been checked by the authors, who take full responsibility for the content of this article.

\subsection*{Acknowledgements} The authors thank Luciano Abadías, Jos\'e E. Gal\'e, Alejandro Mahillo and Jes\'us Oliva-Maza for  several comments, corrections and suggestions that led to an improved version of this paper.
%The author has been partially supported by PID2022-137294NB-I00, DGI-FEDER, of the MCEI and Project E48-20R, Gobierno de Arag\'on, Spain.

%The author wishes to dedicate this paper to Klair Sauvignon


\begin{thebibliography}{999}

\bibitem{AM2018} L. Abadias and P.J. Miana, {\it Generalized {C}es\`aro operators, fractional finite differences and gamma functions,} J. Funct. Anal. {\bf 274}(5) (2018), 1424--1465.



\bibitem{AMM} L. Abadias, A. Mahillo and P.J. Miana, {\it  {C}es\`aro-Hardy operators on $L^p[0,1]$: fine spectrum, weighted Koopman semigroups and invariant subspaces,} preprint  (2024).



%\bibitem{BCD} F. Bracci, M.D. Contreras and S. Diaz-Madrigal {\it Continuous semigroups of holomorphic self-maps of the unit disc}. Springer Monographs in Mathematics, Springer Nature Switzerland AG, 2020.


\bibitem{Bruijn} N. G. de Bruijn, {\it Asymptotic Methods in Analysis,} 3rd ed., Dover Publications, New York, 1981.


\bibitem{CarbonaroDragicevic} A. Carbonaro and O. Dragi\v{c}evi\'c, {\it Functional calculus for generators of symmetric contraction semigroups}, Duke Math. J. {\bf 166} (2017), 937--974.

\bibitem{Chihara} T.S. Chihara, {\it An Introduction to Orthogonal Polynomials}. Gordon and Breach,
New York, 1978.

 \bibitem{CowenMacCluer} C. C. Cowen and B. D. MacCluer, {\it Composition Operators on Spaces of Analytic Functions}, Studies in Advanced Mathematics, CRC Press, Boca Raton, FL, 1995.

\bibitem{Davies} E. B. Davies, {\it Heat Kernels and Spectral Theory}, Cambridge Tracts in Mathematics, vol. 92, Cambridge University Press, Cambridge, 1989.

\bibitem{Ed} D.E. Edmunds and D. Evans, {\it Spectral theory and differential operators}, Oxford Mathematical Monographs, The Clarendon Press, Oxford University Press, New-York,  1987
 
 \bibitem{En-Na-00} K.-J. Engel, R. Nagel, {\it One-parameter semigroups for linear evolution equations}. Graduate Texts in Mathematics, vol. {\bf{194}} Springer-Verlag,
New York, 2000.

\bibitem{FlajoletSedgewick} P. Flajolet and R. Sedgewick, {\it Analytic Combinatorics}, Cambridge University Press, Cambridge, 2009.

\bibitem{Gohberg} I. Gohberg, S. Goldberg, and M. A. Kaashoek, {\it Classes of Linear Operators (Vol. 1)}. Birkhäuser, Basilea, 1990. 


%\bibitem{HillePhillips} E.~Hille and R.~S. Phillips, \emph{Functional Analysis and Semi-Groups}, American Mathematical Society Colloquium Publications, Vol.~31, American Mathematical Society, Providence, RI, 1957.

\bibitem{KKG} T. Koornwinder, A. Kostenko and G. Teschl, {\it Jacobi polynomials, Bernstein-type inequalities and dispersion estimates for the discrete Laguerre operator}, Advances in Mathematics  {\bf 333} (2018), 796--821.

\bibitem{Kos1} A. Kostenko and G. Teschl, {\it Dispersion Estimates for the Discrete Laguerre Operator}, Letters in Mathematical Physics, {\bf 106}, (2016), 545--555.

\bibitem{Kos2} A. Kostenko, {\it Heat kernels of the discrete Laguerre operators}, Letters in Mathematical Physics, {\bf 111}, (2021), Article 32.






\bibitem{li} Yu-Tian Li, {\it The Koornwinder--Kostenko--Teschl Conjecture for Jacobi Polynomials and the Discrete Laguerre Phase Transition}, (2026), ArXiv:2608.30486.

\bibitem{MOS} W. Magnus, F. Oberhettinger, R. P. Soni {\it Formulas and Theorems for the Special Functions of Mathematical Physics}, Springer-Verlag, Berlin  1966.

 \bibitem{Mi} P. J. Miana, {\it Two Koopman semigroups on discrete Lebesgue space,} (2025) ArXiv, https://doi.org/10.48550/arXiv.2511.13868

 \bibitem{Ouha} E.M. Ouhabaz, Analysis of Heat Equations on Domains, London Mathematical Society Monographs Series, vol. 31, Princeton University Press, Princeton, NJ, 2005.

\bibitem{Si} A. Siskakis {\it Semigroups of composition operators on spaces of analytic functions, a review}.
Contemp. Math. 213, 229--252;  Am. Math. Soc., Providence, RI (1998).

\bibitem{Stein} E. M. Stein, {\it Topics in Harmonic Analysis Related to the Littlewood--Paley Theory}, Annals of Mathematics Studies, vol. 63, Princeton University Press, Princeton, NJ, 1970.

\bibitem{Szego}  G. Szegő, {\it Orthogonal Polynomials,} 4th ed., American Mathematical Society Colloquium Publications, Vol. 23, American Mathematical Society, Providence, RI, 1975.



















%\bibitem{Ka-01} Y. Kanjin, {\it The Hausdorff operators on the real Hardy spaces $H^p(\mathbb{R}),$} Studia Math. {\bf 148} (2001), no. 1, 37-45.









   
%\bibitem{Ma-Sa-01} C. Martinez, M. Sanz, {\it The theory of fractional powers of operators,} North Holland Mathematical Studies, {\bf 187}, Elsevier, Amsterdam, London, New York, 2001.





























\bibitem{Teschl} G. Teschl, {\it Jacobi Operators and Completely Integrable Nonlinear Lattices}, Mathematical Surveys and Monographs, vol. 72, American Mathematical Society, Providence, RI, 2000.

\end{thebibliography}
\end{document}